\documentclass[a4paper]{amsart}
\usepackage{enumerate}
\usepackage{mathrsfs}
\usepackage{enumitem}
\usepackage{comment}
\usepackage{amsmath,amsfonts,amssymb}
\usepackage{array}
\usepackage{url}
\usepackage[caption=false]{subfig}
\usepackage[font=small]{caption}
\usepackage{pgfplots}

\newtheorem{theorem}{Theorem}
\newtheorem{lemma}[theorem]{Lemma}
\newtheorem{coro}[theorem]{Corollary}
\newtheorem{assumption}[theorem]{Assumption}
\newtheorem{prop}[theorem]{Proposition}
\theoremstyle{definition}
\newtheorem{definition}[theorem]{Definition}

\theoremstyle{remark}
\newtheorem{remark}[theorem]{Remark}

\numberwithin{theorem}{section}
\numberwithin{equation}{section}

\usepackage{graphicx,epstopdf}

\usepackage{algorithm}
\usepackage{algpseudocode}
\usepackage{float}

\usepackage{xcolor}

\usepackage[normalem]{ulem}
\usepackage{booktabs}

\begin{document}

\title[Numerical diffusion control]{On coupled Hamilton--Jacobi--Bellman equations and the simulation of diffusion-control games}

\author[D. Gallistl]{Dietmar Gallistl}
\author[A. Mousavi]{Amireh Mousavi}
\address{Institute of Mathematics, Friedrich-Schiller-Universität Jena, 07743 Jena, Germany}
\email{dietmar.gallistl [at] uni-jena.de ,  amireh.mousavi [at] uni-jena.de}

\thanks{This work was supported by the European Research Council (ERC Project DAFNE, grant agreement No. 891734).}

\begin{abstract}
 A strongly coupled system of Hamilton--Jacobi--Bellman
 equations arising from the finite-player diffusion control 
 game introduced by [Ankirchner et al., Math. Oper. Res., 49 (2024)]
 is analyzed.
 For the purpose of numerical approximation,  
 a formulation on bounded domains with suitable boundary conditions
 and approximate terminal data is proposed.
 For the resulting system, the existence of 
 certain limit solutions is established through a regularization limit.
 Under the Cordes condition, further regularity of the limit solutions 
 is obtained.
 Furthermore, a numerical approximation method for the time-dependent system
 is proposed and experimentally assessed for the both the two- and the 
 three-player case.
 The numerical results also give insight in the behavior of the
 regularization limit.
\end{abstract}

\maketitle

	\section{Introduction}
	\label{intro}
	
	This work is concerned with the analysis and numerical approximation of a class of strongly coupled Hamilton--Jacobi--Bellman (HJB) systems arising from finite-player diffusion control games.
	The motivation comes from the ranking games studied in \cite{Ankirchner-Kazi-Wendt-Zhou}, in which players compete by controlling the diffusion intensities of their individual state processes over a fixed time horizon.
	Since the reward of each player depends on their terminal position relative to those of the other players, the choice between risk-taking and risk-avoidance is an essential feature of the game.
	The mathematical problem of determining the value functions and the associated control strategies leads to a system of nonlinear second-order partial differential equations.
	The setting of the ranking game from \cite{Ankirchner-Kazi-Wendt-Zhou}
	is reviewed in Section~\ref{sec:diffusion-control-games} below.
	
	For the analysis and numerical approximation of the game, a formulation on a bounded spatial domain is proposed, together with artificial Dirichlet boundary conditions and an approximation of the discontinuous terminal data.
	This motivates the study of the following coupled HJB system
	\begin{equation}
		\label{eq:HJB-introduction}
		\begin{gathered}
			\partial_t u_j
			-\sum_{i=1}^{d}a_i[u_i]\partial_{x_ix_i}u_j
			+c_ju_j=f_j
			\quad\text{in }\Omega \times (0,T],
			\\
			u_j|_{t=0}=0
			\quad\text{in }\Omega,
			\qquad
			u_j=0
			\quad\text{on }\partial\Omega\times(0,T],
		\end{gathered}
		\qquad j=1,\ldots,d,
	\end{equation}
	where $\Omega\subset\mathbb{R}^d$ is a bounded domain.
	Here, $f_j$ are prescribed source terms, $c_j$ are nonnegative bounded coefficients, and the nonlinear diffusion coefficients are determined by
	\[
	a_i[u_i](\boldsymbol{x},t)
	\in
	\operatorname*{arg\,max}_{\alpha\in[\sigma_1,\sigma_2]}
	\left\{
	\alpha\partial_{x_ix_i}u_i(\boldsymbol{x},t)
	\right\},
	\qquad i=1,\ldots,d,
	\]
	with $0<\sigma_1<\sigma_2$.
	
	While \cite{Ankirchner-Kazi-Wendt-Zhou} employs a mean-field approach to study approximate Nash equilibria for large games, the present work considers the finite-player game directly.
	This distinction is also reflected in the structure of the associated PDE systems.
	In the classical mean-field game formulation, an HJB equation is coupled with a Kolmogorov--Fokker--Planck equation describing the evolution of the distribution of the players \cite{smears2027fully}.
	In contrast, system~\eqref{eq:HJB-introduction} consists entirely of HJB equations, with the diffusion coefficients in each equation depending discontinuously on the second-order derivatives of the value functions of all players.
	It is this coupling through the principal parts of the equations that creates the main analytical difficulty of the system.
	
	The theory of scalar HJB equations is well developed, both from an analytical and a numerical perspective.
	Results on solvability and regularity \cite{safonov1989classical,caffarelli1995fully,Dong-Krylov-Li-2013} have formed the basis for the development and analysis of various finite element methods \cite{jensen2013convergence,Smears-Suli2,Gallistl-Süli, Kawecki&Smears,Gallistl&Tran2}.
	Although each equation in \eqref{eq:HJB-introduction} is uniformly elliptic in its spatial variables for fixed diffusion coefficients, the theory of scalar HJB equations cannot be directly extended to the coupled system.
	Coupled Bellman systems have also been studied in the context of stochastic differential games.
	In particular, \cite{bensoussan2010systems} addresses systems with noncompact coupling through first-order derivatives.
	The system considered here poses a different analytical challenge, since the coupling involves the highest-order derivatives of the unknowns.
	
	To address this difficulty, a regularization of the nonlinear diffusion coefficients is introduced.
	This allows the existence of solutions to the regularized system to be established by combining fixed-point theory with well-posedness results for linear equations in nondivergence form.
	Passing to the limit as the regularization parameter tends to zero, however, requires particular care, since uniform a priori estimates do not, in general, provide strong compactness of the second-order derivatives.
	This motivates the introduction of a notion of limit solution, whose existence is established in both the stationary and time-dependent settings.
	Under the Cordes condition, additional regularity of the limit solutions is obtained, and sufficient conditions for identifying a limit solution as a strong solution of the stationary system are provided.
	
	For the numerical simulation of the time-dependent system, a least-squares finite element method based on gradient recovery \cite{Gallistl, Lakkis-Mousavi} is combined with backward Euler time discretization and a policy iteration scheme based on Howard's algorithm \cite{Muller&Ito&Kunisch, Bokanowski&Maroso&Zidani}.
	The policy iteration allows the nonlinear coupled system to be treated through successive solutions of decoupled linear equations.
	The resulting approach is applied to two-player and three-player diffusion control games.
	While the explicit solution available in the two-player case serves as a benchmark, the three-player case provides insight into the value functions and control strategies in the absence of a known explicit solution.
	The numerical experiments also investigate the behavior of the regularized solutions as the regularization parameter tends to zero.
	
	\medskip
	
	The remainder of the paper is organized as follows.
	Section~\ref{sec:diffusion-control-games} introduces the diffusion control game and its HJB formulation on a bounded domain.
	Section~\ref{sec:Stationary-model-regularization} studies the regularized stationary system.
	Section~\ref{Limit-solutions-stationary-system} addresses the existence and Section~\ref{sec:Time-dependent-HJB-systems} extends the analysis to the time-dependent setting.
	Finally, Section~\ref{sec:numerical-diffusion-games} presents the numerical method and computational experiments.
	Appendix~\ref{apx:apriori} summarizes a~priori estimates from
	          PDE theory
	          and
	         Appendix~\ref{exam:regularized-coefficients} is devoted to the exposition of a
			particular choice of regularization.
	
	\medskip
	
	Standard notation for Lebesgue and Sobolev spaces is used throughout this paper.
	For a nonnegative integer $m$ and $1\leq r\leq\infty$, $W^m_r(\Omega)$ denotes the usual Sobolev space of functions in $L_r(\Omega)$ with weak derivatives up to order $m$ in $L_r(\Omega)$, and $\mathring{W}^m_r(\Omega)$ denotes the closure of $C^\infty_c(\Omega)$ in $W^m_r(\Omega)$.
	Throughout this paper, $q$ denotes an arbitrary exponent satisfying $1<q<\infty$, while $p$ denotes an arbitrary exponent satisfying $p\geq 2$ and $d/2<p<\infty$, unless otherwise stated.
	For these exponents, we write
	\[
	W_q:=W^2_q(\Omega)\cap\mathring{W}^1_q(\Omega),
	\qquad
	W_p:=W^2_p(\Omega)\cap\mathring{W}^1_p(\Omega).
	\]
	We denote by $\omega[v]$ the modulus of continuity of a function $v$.
	The symbol $C$ denotes a generic constant that may change from one occurrence to another.
	The notation $C(\dots)$ indicates that the constant depends only on the quantities listed in parentheses.

	\section{Diffusion control games and model approximations}
	\label{sec:diffusion-control-games}
	
	In this section, we introduce the diffusion control game and derive its associated coupled HJB system.
	We then construct artificial Dirichlet boundary values for the problem on bounded domains and introduce an approximation of the discontinuous terminal data.

	\subsection{The diffusion control game and its HJB system}
	\label{subsec:controlgame}
	
	We consider a diffusion control game with $d\geq2$ players and a fixed terminal time $T>0$.
	Each player $j\in\{1,\ldots,d\}$ is associated with a
	state process $X^j$ and seeks to maximize their expected
	terminal reward by controlling the diffusion intensity
	of their state process.
	 
	 Let $0 < \sigma_1 < \sigma_2$ be fixed. The set of admissible strategies is denoted by
	 \[
	 \mathcal A
	 :=
	 \left\{
	 a:\mathbb{R}^d \times [0,T] \to [\sigma_1,\sigma_2]
	 ~ : ~
	 a\ \text{is measurable}
	 \right\}.
	 \]
	 For a strategy profile $\boldsymbol a=(a_1,\ldots,a_d)\in\mathcal A^d$ and an initial
	 condition $(\boldsymbol x,t)\in\mathbb R^d\times[0,T]$, let
	 $\boldsymbol X^{\boldsymbol a;\boldsymbol x,t}
	 =(X^{1,\boldsymbol a;\boldsymbol x,t},\ldots,X^{d,\boldsymbol a;\boldsymbol x,t})$
	 denote the state process on $[t,T]$, given by
	 \[
	 d X_s^{j,\boldsymbol a;\boldsymbol x,t}
	 =
	 a_j\bigl(\boldsymbol X_s^{\boldsymbol a;\boldsymbol x,t}, s\bigr)\, d W_s^j,
	 \quad s\in[t,T],
	 \qquad
	 X_t^{j,\boldsymbol a;\boldsymbol x,t}=x_j,
	 \qquad j=1,\ldots,d,
	 \]
	 where $W^1,\ldots,W^d$ are independent Brownian motions. Throughout this derivation, we assume that the state process is well defined for the strategy profiles under consideration.
	 Thus, each player controls the diffusion coefficient of their own state, while their strategy may depend on the states of all players.
	 
	 For $\boldsymbol{x}=(x_1,\ldots,x_d)\in\mathbb{R}^d$, let
	 $
	 m(\boldsymbol{x}):=
	 \#\left\{
	 i\in\{1,\ldots,d\}:
	 x_i=\max_{1\leq k\leq d}x_k
	 \right\}.
	 $
	 The terminal reward of player $j$ is defined by
	 \begin{equation*}
	 	r_j(\boldsymbol{x}):=
	 	\begin{cases}
	 		\displaystyle\frac{1}{m(\boldsymbol{x})},
	 		& x_j=\displaystyle\max_{1\leq k\leq d}x_k,\\[6pt]
	 		0,
	 		& x_j<\displaystyle\max_{1\leq k\leq d}x_k.
	 	\end{cases}
	 \end{equation*}
	 Given a strategy profile $\boldsymbol a$, the expected reward of player $j$, starting from the state $\boldsymbol x\in\mathbb R^d$ at time $t$, is
	 \[
	 J_j(\boldsymbol x, t,\boldsymbol a)
	 :=
	 \mathbb{E}\bigl[
	 r_j\bigl(\boldsymbol X_T^{\boldsymbol a;\boldsymbol x,t}\bigr)
	 \bigr].
	 \]	 
	 A strategy profile
	 $\boldsymbol a^*=(a_1^*,\ldots,a_d^*)\in\mathcal A^d$
	 is a Nash equilibrium if no player can improve their
	 expected reward by changing their own strategy while
	 the other players keep their strategies fixed.
	 More precisely, for every $j$ and every $(\boldsymbol x,t)\in\mathbb R^d\times[0,T]$,
	 \[
	 J_j(\boldsymbol x, t,\boldsymbol a^*)
	 =
	 \sup_{a\in\mathcal A}
	 J_j
	 \bigl(
	 \boldsymbol x, t,
	 a_1^*,\ldots,a_{j-1}^*,a,
	 a_{j+1}^*,\ldots,a_d^*
	 \bigr).
	 \]
	 Suppose now that a Nash equilibrium $\boldsymbol a^*$ exists. For each player $j$, the corresponding value function is defined by
	 \[
	 u_j(\boldsymbol x, t)
	 :=
	 \sup_{a\in\mathcal A}
	 J_j
	 \bigl(
	 \boldsymbol x, t,
	 a_1^*,\ldots,a_{j-1}^*,a,
	 a_{j+1}^*,\ldots,a_d^*
	 \bigr).
	 \]
	 The dynamic programming principle \cite{FlemingSoner2006} then yields the following coupled system of HJB equations for $j=1,\ldots,d$ 
	 \begin{equation*}
	 	\begin{aligned}
	 		-\partial_t u_j(\boldsymbol{x},t)
	 		-
	 		\frac12
	 		\sup_{\alpha\in[\sigma_1,\sigma_2]}
	 		\left\{
	 		\alpha^2\partial_{x_j x_j}u_j(\boldsymbol{x},t)
	 		\right\}
	 		&\\
	 		-
	 		\frac12
	 		\sum_{\substack{i=1\\i\neq j}}^d
	 		(a_i^*(\boldsymbol{x},t))^2
	 		\partial_{x_i x_i}u_j(\boldsymbol{x},t)
	 		&=0,
	 		\quad
	 		(\boldsymbol{x},t)\in\mathbb{R}^d\times[0,T),
	 		\\
	 		u_j(\boldsymbol{x},T)
	 		&=r_j(\boldsymbol{x}),
	 		\quad
	 		\boldsymbol{x}\in\mathbb{R}^d.
	 	\end{aligned}
	 \end{equation*}
	 The optimal strategy of player $j$ is therefore formally determined by
	 \begin{equation}
	 	\label{belong:argmax}
	 a_j^*(\boldsymbol x, t)
	 \in
	 \operatorname*{arg\,max}_{\alpha\in[\sigma_1,\sigma_2]}
	 \left\{
	 \alpha^2
	 \partial_{x_j x_j}u_j(\boldsymbol x, t)
	 \right\}.
	 \end{equation}
	 In particular, the maximizing control is determined by the sign of the corresponding second derivative
	 \[
	 a_j^*(\boldsymbol x, t)
	 =
	 \begin{cases}
	 	\sigma_2,
	 	& \partial_{x_j x_j}u_j(\boldsymbol x, t)>0,
	 	\\
	 	\sigma_1,
	 	& \partial_{x_j x_j}u_j(\boldsymbol{x}, t)<0,
	 \end{cases}
	 \]
	 with any choice in $[\sigma_1,\sigma_2]$ being optimal when $\partial_{x_j x_j}u_j(\boldsymbol{x}, t)=0$.
	 
	 The second-order coefficients in the equation for $u_j$ thus depend on the second-order derivatives of all
	 components, giving rise to the \emph{strongly coupled},
	 \emph{fully nonlinear} system studied below.

	For two players, an equilibrium is explicitly known \cite{Ankirchner-Kazi-Wendt-Zhou}:
	each player chooses the larger volatility when behind and the smaller volatility
	when ahead, that is,
	\[
	a_1^*(\boldsymbol x,t)=
	\begin{cases}
		\sigma_2, & x_1<x_2,\\
		\sigma_1, & x_1>x_2,
	\end{cases}
	\qquad
	a_2^*(\boldsymbol x,t)=
	\begin{cases}
		\sigma_2, & x_2<x_1,\\
		\sigma_1, & x_2>x_1,
	\end{cases}
	\]
	with an arbitrary choice in $[\sigma_1,\sigma_2]$ when $x_1=x_2$.
	The corresponding solution of the coupled HJB system is given, for
	$(\boldsymbol x,t)\in\mathbb R^2\times[0,T)$, by
	\begin{align*}
		u_1(\boldsymbol{x},t)
		=
		\Phi\left(
		\frac{x_1-x_2}
		{\sqrt{(T-t)(\sigma_1^2+\sigma_2^2)}}
		\right),
		\qquad
		u_2(\boldsymbol{x},t)=
		1-u_1(\boldsymbol{x},t)
	\end{align*}
	and $u_j(\boldsymbol x,T)=r_j(\boldsymbol x)$, where $\Phi$ denotes the cumulative
	distribution function of the standard normal distribution.

	\subsection{Domain truncation and approximation of boundary and terminal values}
	
	For numerical computations, we truncate the unbounded
	state space $\mathbb R^d$ to a bounded open domain
	$\Omega\subset\mathbb R^d$ and prescribe artificial
	Dirichlet boundary conditions on
	$\partial\Omega\times[0,T)$.
	Ideally, the Dirichlet boundary values would be given
	by the restrictions of the value functions $u_j$ of
	the original game to $\partial\Omega\times[0,T)$.
	However, these values are generally unknown, since
	their evaluation requires knowledge of the equilibrium
	controls.

	To construct explicit artificial boundary values,
	we consider a reference diffusion process in which
	all players use the same fixed volatility
	$\bar\sigma\in[\sigma_1,\sigma_2]$.
	Fix $(\boldsymbol x,t)\in\mathbb R^d\times[0,T)$ with
	$\boldsymbol x=(x_1,\ldots,x_d)$, and define the reference process
	$\widehat{\boldsymbol X}=(\widehat X^1,\ldots,\widehat X^d)$ on $[t,T]$ by
	\begin{equation}
		\label{eq:game-reference-process}
		d\widehat X_s^j
		=
		\bar{\sigma}\,dW_s^j,
		\qquad
		\widehat X_t^j=x_j,
		\qquad
		s\in[t,T],
		\quad j=1,\ldots,d.
	\end{equation}
	Integrating \eqref{eq:game-reference-process} yields
	$
		\widehat X_T^j
		=
		x_j+\bar\sigma\sqrt{T-t}\,Z_j,
	$	
	where $Z_1,\ldots,Z_d$ are independent standard
	normal random variables.
	We define the approximate boundary value for player $j$ by
	\begin{equation*}
		\label{eq:game-approx-boundary-prob}
		\widehat g_j(\boldsymbol{x},t)
		:=
		\mathbb{P}\left(
		\widehat X_T^j>
		\max_{i\neq j}\widehat X_T^i
		\right).
	\end{equation*}
	To obtain an explicit representation, we condition
	on $Z_j=z$.
	In what follows we write
	\[
	\check x_{i,j} = \frac{x_j-x_i}{\bar{\sigma}\sqrt{T-t}},
	\qquad i,j=1,\ldots,d,
	\]
	where we suppress the dependence of $\check x_{i,j}$ on $t$ and $\bar\sigma$
	in the notation.
	For each $i\neq j$, we have
	\[
		\mathbb{P}\left(
		\widehat X_T^j>\widehat X_T^i
		\,\middle|\, Z_j=z
		\right)
         =
		\mathbb{P}\left(
		Z_i<
		z+\check x_{i,j}
		\right)
		=
		\Phi\left(
		z+\check x_{i,j}
		\right).
	\]
	Since the random variables $Z_1, \dots, Z_d$ are
	independent, it follows that
	\[
		\mathbb{P}\left(
		\widehat X_T^j>\widehat X_T^i
		\text{ for every }i\neq j
		\,\middle|\,Z_j=z
		\right)
        =
		\prod_{\substack{i=1\\i\neq j}}^d
		\Phi\left(
		z+\check x_{i,j}
		\right).
	\]
	Averaging with respect to the distribution of $Z_j$
	yields
	\begin{equation}
		\label{eq:game-boundary-general}
		\widehat g_j(\boldsymbol{x},t)
		=
		\int_{-\infty}^{\infty}
		\varphi(z)
		\prod_{\substack{i=1\\i\neq j}}^d
		\Phi\left(
		z+\check x_{i,j}
		\right)\,dz,
	\end{equation}
	where
	$
	\varphi(z)
	=
	(\sqrt{2\pi})^{-1}
	\exp(-z^2/2)
	$
	is the standard normal probability density function.
	
	We choose the reference volatility $\bar\sigma$ so
	that the approximate boundary values coincide with
	the exact value functions of the two-player game.
	For $d=2$, using the identity $
	\int_{-\infty}^{\infty}
	\varphi(z)\Phi(z+a)\,dz
	=
	\Phi(a/\sqrt{2}),
	$
	equation~\eqref{eq:game-boundary-general} gives
	\[
	\widehat g_1(\boldsymbol x,t)
	=
	\Phi\left(\frac{\check x_{2,1}}{\sqrt2}\right),
	\qquad
	\widehat g_2(\boldsymbol x,t)
	=
	\Phi\left(\frac{\check x_{1,2}}{\sqrt2}\right).
	\]
	Comparing these expressions with the exact two-player
	value functions determines the reference volatility as
	$		\bar{\sigma}
	=
	\sqrt{(\sigma_1^2+\sigma_2^2)/2}$.
	This choice also yields a consistency property for
	the $d$-player game: if the states of all but two
	players tend to $-\infty$, while the states of the
	two remaining players are fixed, then the approximate
	boundary values of the former players tend to zero,
	while those of the latter two converge to the exact
	two-player value functions.
	Moreover, $\sum_{j=1}^d\widehat g_j(\boldsymbol x,t)=1$, in agreement with the constant-sum structure of the game, and
	$\widehat g_j(\boldsymbol x,t)\to r_j(\boldsymbol x)$
	as $t\to T^-$ for every $\boldsymbol x\in\mathbb R^d$,
	including at ties.
	With this choice of $\bar\sigma$,
	\eqref{eq:game-boundary-general} becomes
	\begin{equation}
		\label{eq:game-artificial-boundary}
		\widehat g_j(\boldsymbol{x},t)
		=
		\int_{-\infty}^{\infty}
		\varphi(z)
		\prod_{\substack{i=1\\i\neq j}}^d
		\Phi\left(
		z+
		\frac{\sqrt{2}(x_j-x_i)}
		{\sqrt{(T-t)(\sigma_1^2+\sigma_2^2)}}
		\right)\,dz,
	\end{equation}
	for $j=1,\ldots,d$,
	which are the artificial Dirichlet boundary values we propose for bounded domains.
	The resulting truncated coupled HJB system is
	\begin{equation}
		\label{eq:game-truncated-system}
		\begin{gathered}
			-\partial_tu_j
			-\frac12\sum_{i=1}^d
			(a_i^*)^2\partial_{x_ix_i}u_j=0
			\quad\text{in }\Omega\times[0,T),\\
			u_j=\widehat g_j
			\quad\text{on }\partial\Omega\times[0,T),
			\qquad
			u_j(\cdot,T)=r_j
			\quad\text{in }\Omega,
		\end{gathered}
		\qquad j=1,\ldots,d,
	\end{equation}
	where, as in \eqref{belong:argmax}, each $a_i^*$ is determined by the sign of
	$\partial_{x_ix_i}u_i$, now with $u_i$ the solution of
	\eqref{eq:game-truncated-system}.
	
	We further use the functions $\widehat g_j$ to
	approximate the discontinuous terminal data $r_j$.
	For a given $\delta\in(0,T)$, we consider the
	following coupled HJB system:
	\begin{equation}
		\label{eq:game-approximate-terminal-system}
		\begin{gathered}
			-\partial_t u_j
			-\frac12\sum_{i=1}^d
			(a_i^*)^2\partial_{x_ix_i}u_j=0
			\quad\text{in }\Omega\times(0,T-\delta),
			\\
			u_j=\widehat g_j
			~~\text{on }\partial\Omega\times[0,T-\delta],
			~~~~
			u_j(\cdot,T-\delta)
			=\widehat g_j(\cdot,T-\delta)
			~~\text{in }\Omega,
		\end{gathered}
		\quad j=1,\ldots,d.
	\end{equation}
	Since $\widehat g_j(\cdot,T-\delta)$ converges
	pointwise to $r_j$ as $\delta\to0^+$ and
	$0\leq\widehat g_j\leq1$, the dominated convergence
	theorem yields
	\begin{equation*}
		\label{eq:terminal-data-convergence}
		\lim_{\delta\to0^+}
		\|\widehat g_j(\cdot,T-\delta)-r_j\|_{L_q(\Omega)}
		=0,
		\qquad 1\leq q<\infty.
	\end{equation*}
	For each fixed $\delta>0$, this approximation provides smooth and compatible lateral boundary and terminal data.
	Moreover, introducing the transformed unknowns
	$v_j:=u_j-\widehat g_j$ reduces
	\eqref{eq:game-approximate-terminal-system}
	to a coupled HJB system with homogeneous lateral boundary and terminal conditions, allowing us to employ the analytical framework developed in the subsequent sections.	

	\section{Stationary model problem and its regularization}
	\label{sec:Stationary-model-regularization}
	
	We first study the stationary counterpart of the coupled HJB system.
	For simplicity of notation, we replace the diffusion coefficients $(a_i^*)^2/2$ by $a_i$ and denote their positive lower and upper bounds again by $\sigma_1$ and $\sigma_2$, respectively.
	Moreover, nonhomogeneous Dirichlet boundary conditions
	can be incorporated into the analysis by a lifting argument.
	Indeed, let $g_j$ be boundary data admitting an extension
	$G_j\in W^2_p(\Omega)$, and write
	$u_j=\mathring{u}_j+G_j$, $j=1,\ldots,d$.
	Then $\mathring{\boldsymbol{u}}=(\mathring{u}_1, \dots, \mathring{u}_d)$ vanishes on $\partial\Omega$
	and satisfies a system of the same form, with coefficients
	$a_i[\mathring{u}_i+G_i]$ and right-hand sides
	\[
	f_j-\sum_{i=1}^{d}
	a_i[\mathring{u}_i+G_i]\,\partial_{x_ix_i}G_j+c_jG_j,
	\qquad j=1,\ldots,d.
	\]
	Although these right-hand sides depend on
	$\mathring{\boldsymbol{u}}$, they are bounded in
	$L_p(\Omega)$ uniformly in $\mathring{\boldsymbol{u}}$,
	since $\sigma_1\leq a_i\leq\sigma_2$.
	The analysis below can therefore be adapted to
	nonhomogeneous Dirichlet boundary conditions with minor
	modifications. For simplicity, we consider homogeneous
	Dirichlet boundary conditions with prescribed right-hand
	sides $f_j$, $j=1,\ldots,d$.
	
	Let $\Omega \subset \mathbb{R}^d$, with $d \ge 2$, be an open and bounded domain with $C^{1,1}$ boundary. 
	Given any
	$\boldsymbol{f} := \left( f_1, \dots, f_d \right)  \in (L_p(\Omega))^d$, and $\boldsymbol{c}:= \left( c_1, \dots, c_d \right)  \in (L_{\infty}(\Omega))^d$ with $c_j \geq 0$ a.e. in $\Omega, ~ j= 1, \dots, d$,
	we consider the coupled system of HJB equations, given by
	\begin{equation}
		\label{coupled-HJB-main}
		F_j[\boldsymbol{u}]- c_j u_j = f_j 
			 \text{ in } \Omega
			\qquad\text{and}\qquad
			u_j = 0
			 \text{ on } \partial\Omega,
		\qquad j=1,\dots,d ,
	\end{equation}
	 where for $\boldsymbol u=(u_1,\ldots,u_d)$,
	 $$
	 F_j[\boldsymbol{u}]:=\sum_{i=1}^{d} a_i[u_i]\, \partial_{x_i x_i} u_j.
	 $$
	 For any $v\in W^{2}_q(\Omega)$ and $i=1,\dots,d$, 
	the nonlinear coefficients are defined by
	\[
	a_i[v](\boldsymbol{x})
	\in
	\operatorname*{arg\,max}_{\alpha \in [\sigma_1,\sigma_2]}
	\left\lbrace   \alpha \, \partial_{x_i x_i} v (\boldsymbol{x}) \right\rbrace 
	=
	\begin{cases}
		\left\lbrace \sigma_1\right\rbrace , & \partial_{x_i x_i} v(\boldsymbol{x}) < 0, \\
		[\sigma_1, \sigma_2], & \partial_{x_i x_i} v(\boldsymbol{x}) = 0,
		\\
		\left\lbrace \sigma_2 \right\rbrace , & \partial_{x_i x_i} v(\boldsymbol{x}) > 0,
	\end{cases} 
	\quad \text{for a.e.\ } \boldsymbol{x}\in\Omega .
	\]
	For each $v\in W^2_q(\Omega)$, we denote by $a_i[v]$ 
	a fixed measurable selection from the above argmax set.
	The coupling in the system arises through these terms.
	The low-order terms $c_ju_j$ may be relevant for implicit time discretizations
	of the parabolic problem.
	
	We aim at establishing the existence of
	solutions to \eqref{coupled-HJB-main} by fixed-point arguments.
	However, the coefficient operators
	$a_i:W_q\to L_\infty(\Omega)$ are discontinuous
	and noncompact, which prevents a direct application of
	fixed point theorems.
	This motivates the regularization introduced below.
	
	\subsection{Regularized system: existence and uniform estimates}
	\label{sec:Regularized-system}
	
	We will propose a regularized version of system~\eqref{coupled-HJB-main}.
	We then establish the existence of solutions and derive uniform estimates, which will be used in the next section to study the limit as the regularization parameter tends to zero.
	We consider 
	\begin{equation}
		\label{coupled-HJB-regularized}
			F_{j,\varepsilon} [\boldsymbol{u}_{\varepsilon}]
			-
			c_j\, u_{j,\varepsilon}
			=
			f_j
			 \text{ in } \Omega
			\qquad\text{and}\qquad
			u_{j,\varepsilon} = 0
			 \text{ on } \partial\Omega,
		\qquad j=1,\dots,d ,
	\end{equation}
	where for $\boldsymbol u_{\varepsilon}=(u_{1, \varepsilon},\ldots,u_{d, \varepsilon})$,
	$$
	F_{j, \varepsilon} [\boldsymbol{u}_{\varepsilon}]:=
	\sum_{i=1}^d  
	a_{i,\varepsilon}\!\left[u_{i,\varepsilon}\right]\,
			\partial_{x_i x_i} u_{j,\varepsilon}.
	$$
	For $i=1,\dots,d$, the regularized coefficient operators
	$a_{i,\varepsilon}\colon W^2_q(\Omega)\to C(\overline{\Omega})$ are
	supposed to satisfy the following properties:
	\begin{enumerate}
		\item 
		The operators $a_{i,\varepsilon}$ are continuous and compact.
		\item 
		For any $v\in W_q$ and a.e. $\boldsymbol{x}\in\Omega$,
		\begin{equation*}
			\lim_{\varepsilon \to 0}
			\text{dist}\left( 
			a_{i,\varepsilon}[v](\boldsymbol{x})
			,
			\operatorname*{arg\,max}_{\alpha \in [\sigma_1,\sigma_2]}
			\left\lbrace   \alpha\, \partial_{x_i x_i} v (\boldsymbol{x}) \right\rbrace   
			\right)  = 0 .
		\end{equation*}
		\item
		For any $v\in W_q$ there holds
		$
			\sigma_1 \le a_{i,\varepsilon}[v](\boldsymbol{x}) 
			\le
			\sigma_2
			\quad \text{for every \ } \boldsymbol{x}\in\Omega .
		$
		\item
		The family $\left\lbrace  a_{i, \varepsilon}[v] : v \in W_q \right\rbrace $ has a modulus of continuity independent of $v$ (in particular, independent of $\left| v \right|_{W^{2}_q(\Omega)} $), possibly depending on $\varepsilon$.
	\end{enumerate}
	
	For any $\boldsymbol{v}:=(v_1,\dots,v_d)
	\in(W^2_q(\Omega))^d$, we write
	\[
	\boldsymbol{a}_{\varepsilon}[\boldsymbol{v}]
	:=
	\left(
	a_{1,\varepsilon}[v_1],\dots,
	a_{d,\varepsilon}[v_d]
	\right).
	\]
	For a coefficient vector $\boldsymbol{a}:=(a_1,\dots,a_d)$,
	we also define
	\[
	\mathcal L^{\boldsymbol a}v
	:=
	\sum_{i=1}^d a_i\,\partial_{x_i x_i}v.
	\]
	Appendix~\ref{exam:regularized-coefficients}
	provides an example of a regularization satisfying the above properties.
	
	We next recall a well-posedness result for linear equations with continuous coefficients and establish stability with respect to the diffusion coefficients. Together with Schaefer's fixed point theorem, these results will be used to prove the existence of solutions to the regularized system~\eqref{coupled-HJB-regularized}.
	\begin{prop}[well-posedness and stability with respect to
		diffusion coefficients]
		\label{lem:well-posedness-linear-equation-smooth-coefficients}
		Let the diffusion coefficients
		$\boldsymbol{a}=(a_1,\dots,a_d)$
		 belong to $\bigl(C(\overline{\Omega})\bigr)^d$ and satisfy
		\[
		\sigma_1\le a_i(\boldsymbol{x})\le\sigma_2
		\quad \text{for all } \boldsymbol{x}\in\Omega,
		\qquad i=1,\dots,d.
		\]
		Let $c\in L_\infty(\Omega)$ with $c\ge0$ a.e.,
		$f\in L_q(\Omega)$, and $g\in W^2_q(\Omega)$ with $1< q< \infty$.
		Then the problem
		\begin{equation*}
			\mathcal L^{\boldsymbol a} u-c \, u=f
			\quad\text{in }\Omega,
			\qquad
			u=g
			\quad\text{on }\partial\Omega
		\end{equation*}
		admits a unique solution $u\in W^2_q(\Omega)$.
		Moreover,
		\begin{equation}
			\label{ineq:stability-solution-continuous-coefficients}
			\|u\|_{W^2_q(\Omega)}
			\le C_{\ref{ineq:stability-solution-continuous-coefficients}}
			\left(
			\|f\|_{L_q(\Omega)}
			+\|g\|_{W^2_q(\Omega)}
			\right),
		\end{equation}
		where $C_{\ref{ineq:stability-solution-continuous-coefficients}}(\Omega, q, \sigma_1, \sigma_2, \|c\|_{L_\infty(\Omega)}, \boldsymbol{\omega}[\boldsymbol{a}])>0$.
		Furthermore, let $\bar{\boldsymbol{a}}$
		satisfy the same assumptions, and let 
		$\bar u$ be the corresponding solution with the same
		data $c$, $f$, and $g$. Then
		\begin{equation}
			\label{ineq:stability-coefficients}
			\|u-\bar u\|_{W^2_q(\Omega)}
			\le
			C_{\ref{ineq:stability-coefficients}}
			\left(
			\|f\|_{L_q(\Omega)}
			+\|g\|_{W^2_q(\Omega)}
			\right)
			\| \boldsymbol{a} - \bar{\boldsymbol{a}}\|_
			{L_\infty(\Omega)},
		\end{equation}
		where $C_{\ref{ineq:stability-coefficients}}(\Omega,  q, \sigma_1, \sigma_2,
		\|c\|_{L_\infty(\Omega)},
		\boldsymbol{\omega}[\boldsymbol{a}],
		\boldsymbol{\omega}[\bar{\boldsymbol{a}}] )>0$.
	\end{prop}
	\begin{proof}
		Existence, uniqueness, and
		estimate~\eqref{ineq:stability-solution-continuous-coefficients} follow from \cite[Theorem~9.15 and Lemma~9.17]{gilbarg2001elliptic}.
		To prove~\eqref{ineq:stability-coefficients}, set
		$w= u-\bar u$, and $\boldsymbol{\delta}:=\bar{\boldsymbol{a}} - \boldsymbol{a}$. Subtracting the corresponding
		equations yields
		\[
		\mathcal L^{\boldsymbol a} w- c \, w
		=
		\mathcal L^{\boldsymbol \delta} \bar u
		\quad\text{in }\Omega,
		\qquad
		w=0
		\quad\text{on }\partial\Omega.
		\]
		Applying the stability estimate 
		\eqref{ineq:stability-solution-continuous-coefficients}
		first to $w$ and then to $\bar u$ gives
		\begin{multline*}
			\|w\|_{W^2_q(\Omega)}
			\le
			C_{\ref{ineq:stability-solution-continuous-coefficients}} 
			\left\|
			\mathcal{L}^{\boldsymbol \delta }\bar u
			\right\|_{L_q(\Omega)}
			\le
			C_{\ref{ineq:stability-solution-continuous-coefficients}}
			\|\boldsymbol \delta\|_
			{L_\infty(\Omega)}
			\|\bar u\|_{W^2_q(\Omega)}
			\\
			\le
			C
			\left(
			\|f\|_{L_q(\Omega)}
			+\|g\|_{W^2_q(\Omega)}
			\right)
			\| \boldsymbol \delta \|_{L_\infty(\Omega)}.
		\end{multline*}
	\end{proof}
	We recall Schaefer's fixed point theorem
	\cite[Section~9.2.2, Theorem~4]{evans2010partial}.
	Let $X$ be a Banach space and let
	$\Psi:X\to X$ be a continuous and compact operator.
	If the set
	\begin{equation}
		\label{set:shauder-theorem}
		\left\lbrace x \in X \big|~ x = \mu \Psi(x)
		~ \text{for some } \mu \in [0,1]
		\right\rbrace 
	\end{equation}
	is bounded, then $\Psi$ has a fixed point in $X$, i.e., there exists $x \in X$
	such that $\Psi(x)=x$. 
	\begin{lemma}[existence of strong solutions to the regularized system]
		\label{lem:well-posedness-regularized-system}
		For any fixed $\varepsilon>0$ and
		$\boldsymbol{f}\in(L_q(\Omega))^d$, there exists a solution
		$
		\boldsymbol{u}_{\varepsilon}
		:=(u_{1,\varepsilon},\dots,u_{d,\varepsilon})
		\in(W_q)^d
		$ 
		to the regularized system~\eqref{coupled-HJB-regularized}.
	\end{lemma}

	\begin{proof}
		We apply Schaefer's fixed-point theorem.
		For a fixed $\varepsilon>0$, define
		$\Psi_{\varepsilon}:(W_q)^d\to(W_q)^d$ by
		\begin{equation*}
			\boldsymbol{v}:=(v_1,\dots,v_d)
			\mapsto
			\Psi_{\varepsilon}(\boldsymbol{v})
			:=\boldsymbol{u}:=(u_1,\dots,u_d),
		\end{equation*}
		where $\boldsymbol{u}\in(W_q)^d$ is the unique solution
		of the decoupled linear system
		\begin{equation*}
			\mathcal L^{\boldsymbol{a}_{\varepsilon}[\boldsymbol v]}
			u_j-c_j u_j=f_j
			\quad\text{in }\Omega,
			\qquad j=1,\dots,d.
		\end{equation*}
		By Proposition~\ref{lem:well-posedness-linear-equation-smooth-coefficients}
		and the uniform bound on the modulus of continuity
		$\boldsymbol{\omega}
		[\boldsymbol{a}_{\varepsilon}[\boldsymbol{v}]]$
		with respect to $\boldsymbol{v}$, we obtain
		\begin{equation}
			\label{ineq:upper-bound-solution-indpendent-v}
			\|\boldsymbol{u}\|_{W^2_q(\Omega)}
			\le
			C_{\ref{ineq:upper-bound-solution-indpendent-v}},
		\end{equation}
		where $C_{\ref{ineq:upper-bound-solution-indpendent-v}}
		\left(
		\Omega,q,\sigma_1,\sigma_2,
		\|\boldsymbol{c}\|_{L_\infty(\Omega)},
		\|\boldsymbol{f}\|_{L_q(\Omega)},
		\varepsilon
		\right)>0$. 
		We first establish continuity.
		Let $\{\boldsymbol{v}_m\}_m\subset(W_q)^d$
		converge to $\boldsymbol{v}\in(W_q)^d$, and set
		$
		\boldsymbol{u}_m
		:=\Psi_{\varepsilon}(\boldsymbol{v}_m)$,
		and
		$\boldsymbol{u}
		:=\Psi_{\varepsilon}(\boldsymbol{v}).
		$
		By the stability estimate~\eqref{ineq:stability-coefficients},
		\[
		\|\boldsymbol{u}_m-\boldsymbol{u}\|_{W^2_q(\Omega)}
		\le
		C
		\left\|
		\boldsymbol{a}_{\varepsilon}[\boldsymbol{v}_m]
		-
		\boldsymbol{a}_{\varepsilon}[\boldsymbol{v}]
		\right\|_{L_\infty(\Omega)}.
		\]
		Since $\boldsymbol{a}_{\varepsilon}$ is continuous,
		the right-hand side tends to zero, proving that
		$\Psi_{\varepsilon}$ is continuous.
		We next establish compactness.
		Let $\{\boldsymbol{v}_m\}_m\subset(W_q)^d$
		be bounded, and set
		$\boldsymbol{u}_m
		:=\Psi_{\varepsilon}(\boldsymbol{v}_m)$.
		By the compactness of
		$a_{i,\varepsilon}:W^2_q(\Omega)\to C(\overline{\Omega})$,
		there exist a subsequence
		$\{\boldsymbol{v}_{m_n}\}_n$ and
		$\bar{\boldsymbol{a}}
		=(\bar a_1,\dots,\bar a_d)
		\in(C(\overline{\Omega}))^d$
		such that
		\begin{equation}
			\label{lim:subsequence-a}
			\lim_{n\to\infty}
			\left\|
			\boldsymbol{a}_{\varepsilon}
			[\boldsymbol{v}_{m_n}]
			-
			\bar{\boldsymbol{a}}
			\right\|_{L_\infty(\Omega)}
			=0.
		\end{equation}
		Moreover,
		$
		\sigma_1\le \bar a_i(\boldsymbol{x})\le\sigma_2$,
		for
		$\boldsymbol{x}\in\overline{\Omega}$,
		and
		$i=1,\dots,d$.
		Let
		$\bar{\boldsymbol{u}}
		:=(\bar u_1,\dots,\bar u_d)\in(W_q)^d$
		be the unique solution of
		\[
		\mathcal L^{\bar{\boldsymbol{a}}}\bar u_j
		-c_j\bar u_j=f_j
		\quad\text{in }\Omega,
		\qquad j=1,\dots,d.
		\]
		By the stability estimate~\eqref{ineq:stability-coefficients} and property~(4) of the regularized coefficient operators, we obtain
		\begin{equation}
			\label{ineq:stability-uncoupled-system}
			\|\boldsymbol{u}_{m_n}
			-\bar{\boldsymbol{u}}\|_{W^2_q(\Omega)}
			\le
			C_{\ref{ineq:stability-uncoupled-system}}
			\left\|
			\boldsymbol{a}_{\varepsilon}
			[\boldsymbol{v}_{m_n}]
			-
			\bar{\boldsymbol{a}}
			\right\|_{L_\infty(\Omega)},
		\end{equation}
		where
		$C_{\ref{ineq:stability-uncoupled-system}}\left( \Omega, q, \sigma_1, \sigma_2, \|\boldsymbol{c}\|_{L_\infty(\Omega)}, \|\boldsymbol{f}\|_{L_q(\Omega)},\varepsilon, \boldsymbol{\omega} [\bar{\boldsymbol{a}}] \right)  >0$.
		By~\eqref{lim:subsequence-a} the right-hand side of \eqref{ineq:stability-uncoupled-system} tends to zero, proving that
		$\left\lbrace \boldsymbol{u}_{m}\right\rbrace_m $ has a convergent subsequence 
		in $(W_q)^d$. Hence, $\Psi_{\varepsilon}$ is compact.
		Finally, let
		$\boldsymbol{v}
		=\mu\Psi_{\varepsilon}(\boldsymbol{v})$
		for some $\mu\in[0,1]$.
		Estimate~\eqref{ineq:upper-bound-solution-indpendent-v}
		implies that the set~\eqref{set:shauder-theorem}
		is bounded for each fixed $\varepsilon>0$.
		Schaefer's fixed-point theorem therefore guarantees
		the existence of
		$\boldsymbol{u}_{\varepsilon}\in(W_q)^d$
		such that
		$\Psi_{\varepsilon}(\boldsymbol{u}_{\varepsilon}) =\boldsymbol{u}_{\varepsilon}$.
		By the definition of $\Psi_{\varepsilon}$,
		$\boldsymbol{u}_{\varepsilon}$ solves the
		regularized system~\eqref{coupled-HJB-regularized}.
	\end{proof}

	\begin{remark}[strong and viscosity solutions]
		The relationship between strong and viscosity solutions to the coupled system \eqref{coupled-HJB-regularized} is not immediate.
		Its investigation requires an appropriate notion of ellipticity and a suitable definition of viscosity solutions for the coupled system.
		These questions are beyond the scope of this work.
	\end{remark}
	To study the limit of solutions to the regularized system as $\varepsilon$ tends to zero, we need estimates that are independent of $\varepsilon$.
	To obtain such estimates, we impose the Cordes
	condition on the diffusion coefficients.
	We say that a diagonal and positive definite $d\times d$ matrix $\boldsymbol{A}$ 
	with diagonal
	entries $a_{i}$ satisfies the Cordes condition \cite[Section 1.2]{maugeri2000elliptic} with some $0<\lambda\leq1$
	if
	\begin{equation}\label{ineq:Cordes-matrix}
	 	\frac{\sum_{i=1}^{d}  a_i^2 }{\left( \sum_{i=1}^{d}a_i \right)^2 }
		\leq
		\frac{1}{d - 1 + \lambda}
		.
	\end{equation}
	\begin{assumption}[Cordes condition]
		\label{assum:cordes-condition}
		We suppose that the regularized coefficients $a_{i,\varepsilon}$, $i=1,\ldots,d$, satisfy the Cordes condition: there exists $\lambda\in(0,1]$, independent of $\varepsilon$, such that for every $\varepsilon>0$, $\boldsymbol{v}:=(v_1,\ldots,v_d)\in(W_q^2(\Omega))^d$, and $\boldsymbol{x}\in\Omega$, the coefficients $a_i:=a_{i,\varepsilon}[v_i](\boldsymbol{x})$ satisfy \eqref{ineq:Cordes-matrix}.
	\end{assumption}
	For $d\geq3$, the uniform bounds
	$\sigma_1\leq a_{i,\varepsilon}[v_i]\leq\sigma_2$
	ensure that Assumption~\ref{assum:cordes-condition}
	holds whenever
	$
	(\sigma_1+\sigma_2)^2/(4\sigma_1\sigma_2)
	<
	d/(d-1).
	$
	For $d=2$, the Cordes condition follows directly from the uniform ellipticity bounds.
	
	For the following a priori estimates, we consider
	solutions $\boldsymbol{u}_{\varepsilon}\in(W_p)^d$,
	whose existence follows from
	Lemma~\ref{lem:well-posedness-regularized-system}
	with $q=p$.
	Under the Cordes condition, the diffusion matrix
	satisfies the cone condition of \cite{kuo2007new}
	with $k=2$ in their notation, uniformly in $\varepsilon$.
	This motivates the restrictions $p\geq2$ and $p>d/2$.
	The following estimates are based on the results
	presented in Appendix~\ref{subsec:elliptic-setting},
	some of which are taken from the literature and
	others are worked out therein.
	
	By the Sobolev embedding
	\cite[Section 5.6.3, Theorem~6]{evans2010partial},
	any solution $\boldsymbol{u}_{\varepsilon}\in(W_p)^d$
	to the regularized system~\eqref{coupled-HJB-regularized}
	also belongs to $(C(\overline{\Omega}))^d$.
	\begin{lemma}[ABP estimate]
		\label{lem:ABP-estimate}
		Let 
		$
		\boldsymbol{u}_{\varepsilon} := \left( u_{1,\varepsilon}, \dots, u_{d,\varepsilon} \right) \in (W_p)^d
		$
		be a solution to the regularized system~\eqref{coupled-HJB-regularized}. Then
		\begin{equation}
			\label{ineq:ABP-estimate}
			\left\| \boldsymbol{u}_{\varepsilon} \right\|_{L_{\infty}(\Omega)}
			\le 
			C_{\ref{ineq:ABP-estimate}}
			\left\| \boldsymbol{f} \right\|_{L_p(\Omega)}
			\quad \text{for all } \varepsilon > 0,
		\end{equation}
		where $C_{\ref{ineq:ABP-estimate}}\bigl(\Omega, p, \sigma_1, \sigma_2, \lambda, \|\boldsymbol{c}\|_{L_{\infty}(\Omega)} \bigr)>0$ is independent of the modulus of continuity of the coefficients.
	\end{lemma}
	\begin{proof}
		The result follows by applying the ABP estimate~\eqref{ineq:ABP-estimate-paper} in the Appendix componentwise to the regularized system~\eqref{coupled-HJB-regularized}; see Lemma~\ref{corollary:ABP-estimate-paper} and Remark~\ref{remark:ABP-estimate-paper}.
	\end{proof}
	\begin{lemma}[Hölder continuity]
		\label{lem:Holder-continuity}
		There exist constants
		$\gamma(d,p,\sigma_1,\sigma_2,\lambda)\in(0,1)$
		and
		\[
		C_{\ref{ineq:Holder-bound}}
		\bigl(\Omega,p,\sigma_1,\sigma_2,\lambda,
		\|\boldsymbol{c}\|_{L_\infty(\Omega)},
		\|\boldsymbol{f}\|_{L_p(\Omega)}\bigr)>0
		\]
		such that any solution
		$\boldsymbol{u}_{\varepsilon}\in(W_p)^d$
		to the regularized system~\eqref{coupled-HJB-regularized}
		belongs to $(C^{0,\gamma}(\overline{\Omega}))^d$
		and satisfies
		\begin{equation}
			\label{ineq:Holder-bound}
			\|\boldsymbol{u}_{\varepsilon}\|_
			{C^{0,\gamma}(\overline{\Omega})}
			\leq C_{\ref{ineq:Holder-bound}}
			\qquad \text{for all }\varepsilon>0.
		\end{equation}
	\end{lemma}
	\begin{proof}
		Applying Lemma~\ref{lemm-Holder-continuity}
		componentwise yields the Hölder estimate, with
		a constant depending additionally on
		$\|\boldsymbol{u}_{\varepsilon}\|_{L_\infty(\Omega)}$.
		By Lemma~\ref{lem:ABP-estimate}, this norm is
		bounded uniformly with respect to $\varepsilon$.
		Since both estimates are independent of the modulus
		of continuity of the diffusion coefficients,
		the desired uniform estimate follows.
	\end{proof}
	
	\begin{remark}
		\label{rem:relaxing-cordes-condition}
		The Cordes condition in
		Assumption~\ref{assum:cordes-condition}
		allows us to obtain the ABP and Hölder estimates
		for right-hand sides in $(L_p(\Omega))^d$
		with $d/2<p<d$ and $p\geq2$.
		For $p\geq d$, estimates~\eqref{ineq:ABP-estimate}
		and~\eqref{ineq:Holder-bound} hold without
		the Cordes condition
		\cite[Theorem~9.1 and Corollary~9.29]{gilbarg2001elliptic}.
	\end{remark}

	\section{Limit solutions to the stationary coupled HJB system}
	\label{Limit-solutions-stationary-system}
	
	Having established the existence of solutions to the
	regularized system, we now study their behavior as
	$\varepsilon$ tends to zero.
	This leads to a notion of solution for the original
	coupled HJB system~\eqref{coupled-HJB-main}, which we
	call a \emph{limit solution}.
	We establish the existence of such solutions, discuss
	their relation to strong solutions, and derive additional
	regularity properties.
	Finally, we show that, under suitable assumptions,
	the $C^{1,1}$ regularity requirement on the domain
	can be relaxed for $d\leq3$.
	
	The notion of limit solution was previously introduced
	for linear equations with measurable diffusion
	coefficients in \cite{safonov1994weak,cerutti1993uniqueness}.
	Here, we extend this notion to the fully nonlinear
	coupled system~\eqref{coupled-HJB-main}.
	
	\begin{definition}[limit solution]
		\label{def:limit-solution-system}
		A function $\boldsymbol{u} := (u_1,\dots,u_d) \in \left( C(\overline{\Omega})\right) ^d$ is called a limit solution of the HJB system \eqref{coupled-HJB-main} if there exists a subsequence $\left\lbrace \boldsymbol{u}_{\varepsilon}\right\rbrace_{\varepsilon} $, not relabeled, of solutions to the regularized system \eqref{coupled-HJB-regularized} such that
		\[
		\lim_{\varepsilon \to 0}
		\left\| \boldsymbol{u}_{\varepsilon} - \boldsymbol{u} \right\|_{C(\overline{\Omega})}
		= 0.
		\]
	\end{definition}
	\begin{theorem}[existence of a limit solution for the coupled HJB system]
		\label{lem:existence-limit-solution}
		Let Assumption~\ref{assum:cordes-condition} hold and $\boldsymbol{f}\in(L_p(\Omega))^d$. Then the strongly coupled HJB system \eqref{coupled-HJB-main} has a limit solution.
	\end{theorem}
	\begin{proof}
		For a sequence $\varepsilon\to0$, let
		$\boldsymbol{u}_{\varepsilon}\in(W_p)^d$
		be corresponding solutions to the regularized
		system~\eqref{coupled-HJB-regularized}.
		By the uniform Hölder estimate~\eqref{ineq:Holder-bound},
		this sequence is uniformly bounded and equicontinuous
		in $(C(\overline{\Omega}))^d$.
		Hence, by the Arzelà--Ascoli theorem
		\cite[Theorem~7.25]{rudin1976principles},
		there exists a subsequence, not relabeled, converging
		uniformly to some
		$\boldsymbol{u}\in(C(\overline{\Omega}))^d$.
		By Definition~\ref{def:limit-solution-system},
		$\boldsymbol{u}$ is a limit solution of the coupled
		HJB system~\eqref{coupled-HJB-main}.
	\end{proof}
	By Remark~\ref{rem:relaxing-cordes-condition},
	the existence of a limit solution to the coupled
	HJB system~\eqref{coupled-HJB-main} can also be
	established without the Cordes condition when $p\geq d$.

	\begin{remark}[limit and strong solutions]
		The approximation property of the regularized coefficients
		stated in the previous section concerns
		$\boldsymbol{a}_\varepsilon[\boldsymbol{v}]$
		for a fixed vector-valued function $\boldsymbol{v}$.
		This property does not directly imply convergence of
		the nonlinear coefficients
		$\boldsymbol{a}_\varepsilon[\boldsymbol{u}_\varepsilon]$
		as $\varepsilon\to0$.
		Consequently, passing to the limit in the nonlinear
		terms and identifying the limiting coefficients as
		optimal controls associated with $\boldsymbol{u}$
		is challenging. Thus, even if a limit solution has
		sufficient regularity, it is not immediate that it is
		a strong solution of the original
		system~\eqref{coupled-HJB-main}.
		Nevertheless, for a limit solution
		$\boldsymbol{u}\in(W_2)^d$, it suffices to establish
		that, along a corresponding subsequence of regularized
		solutions,
		\[
		a_{i,\varepsilon}[u_{i,\varepsilon}]
		\partial_{x_ix_i}u_{j,\varepsilon}
		\rightharpoonup
		a_i[u_i]\partial_{x_ix_i}u_j
		\quad\text{weakly in }L_2(\Omega),
		\qquad i,j=1,\dots,d.
		\]
		Indeed, this convergence ensures that $\boldsymbol{u}$ is a strong solution of
		\eqref{coupled-HJB-main}.
		Conversely, establishing that every strong solution of the
		original system is a limit solution would require showing
		that each such solution can be approximated by solutions
		of the regularized systems, a property that is not
		established here.
	\end{remark}

	\begin{theorem}[strong solvability for the particular regularization]
		\label{lem:strong-solvability-particular-regularization}
		Consider the regularization introduced in
		Appendix~\ref{exam:regularized-coefficients} with $q=2$.
		Let $\boldsymbol{u}$ be a limit solution of the coupled
		HJB system~\eqref{coupled-HJB-main}, and let
		$\{\boldsymbol{u}_{\varepsilon}\}_{\varepsilon}$ be a
		corresponding subsequence of solutions to the regularized
		system~\eqref{coupled-HJB-regularized} converging to
		$\boldsymbol{u}$ in $(C(\overline{\Omega}))^d$.
		If, in addition,
		$\boldsymbol{u}_{\varepsilon}\to\boldsymbol{u}$
		strongly in $(W_2)^d$, then $\boldsymbol{u}$ is a
		strong solution of~\eqref{coupled-HJB-main}.
	\end{theorem}
	\begin{proof}
		By the assumed strong convergence in $(W_2)^d$
		and the boundedness of the extension operator,
		$\widetilde{u}_{i,\varepsilon}\to\widetilde{u}_i$
		strongly in $W^2_2(\mathbb{R}^d)$ for each $i=1,\dots,d$.
		By the triangle inequality and Young's convolution
		inequality, we obtain
		\begin{align*}
			&\left\|
			\eta_\varepsilon*\partial_{x_ix_i}\widetilde{u}_{i,\varepsilon}
			-\partial_{x_ix_i}\widetilde{u}_i
			\right\|_{L_2(\mathbb{R}^d)}
			\\
			&\quad\le
			\left\| \eta_\varepsilon\right\|_{L_1(\mathbb{R}^d)} 
			\left\|\partial_{x_ix_i}
			(\widetilde{u}_{i,\varepsilon}-\widetilde{u}_i)
			\right\|_{L_2(\mathbb{R}^d)}
			+
			\left\|\eta_\varepsilon*\partial_{x_ix_i}\widetilde{u}_i
			-\partial_{x_ix_i}\widetilde{u}_i
			\right\|_{L_2(\mathbb{R}^d)}.
		\end{align*}
		Since $\|\eta_\varepsilon\|_{L_1(\mathbb{R}^d)}=1$,
		the right-hand side tends to zero as $\varepsilon\to0$
		by the strong convergence of the extensions and the
		approximation property of mollifiers.
		Combining this with the strong convergence of
		$u_{i,\varepsilon}$ to $u_i$ in $W^2_2(\Omega)$ gives
		\[
		\lim_{\varepsilon \to 0}
		\left\| 
		S_{i,\varepsilon}[u_{i,\varepsilon}]
		-
		\left( \|u_i\|_{W^2_2(\Omega)}+C_{\ref{oper:convolution-scaled}}\right)^{-1} 
		\partial_{x_ix_i}u_i
		\right\|_{L_2(\Omega)} = 0.
		\]
		Upon passing to a further common subsequence,
		not relabeled, this convergence also holds a.e.\
		in $\Omega$. Defining
		$\Omega_i^\pm:=
		\{\boldsymbol{x}\in\Omega:
		\pm\partial_{x_ix_i}u_i(\boldsymbol{x})>0\}$,
		by the definition of the regularized coefficients
		in~\eqref{oper:regularized-coefficient-convolution},
		we obtain
		\[
		\lim_{\varepsilon\to0}
		a_{i,\varepsilon}[u_{i,\varepsilon}](\boldsymbol{x})
		=
		\begin{cases}
			\sigma_2 & \text{for a.e.\ }\boldsymbol{x}\in\Omega_i^+,\\
			\sigma_1 & \text{for a.e.\ }\boldsymbol{x}\in\Omega_i^-.
		\end{cases}
		\]	
		By the uniform boundedness of the regularized
		coefficients in $L_\infty(\Omega)$, the Banach--Alaoglu
		theorem, and the separability of $L_1(\Omega)$,
		there exist a further common subsequence,
		not relabeled, and functions
		$\bar a_i\in L_\infty(\Omega)$ such that
		$a_{i,\varepsilon}[u_{i,\varepsilon}]
		\overset{*}{\rightharpoonup} \bar a_i$
		in $L_\infty(\Omega)$ for each $i=1,\dots,d$.
		The bounds
		$\sigma_1\leq a_{i,\varepsilon}[u_{i,\varepsilon}]
		\leq\sigma_2$
		are preserved under weak-$*$ convergence.
		Furthermore, by the dominated convergence theorem
		and the uniqueness of the weak-$*$ limit on
		$\Omega_i^\pm$, it follows that
		$\bar a_i=\sigma_2$ a.e.\ in $\Omega_i^+$ and
		$\bar a_i=\sigma_1$ a.e.\ in $\Omega_i^-$.
		Since every value in $[\sigma_1,\sigma_2]$ is optimal
		wherever $\partial_{x_ix_i}u_i=0$, we obtain
		\[
		\bar a_i(\boldsymbol{x})
		\in
		\operatorname*{arg\,max}_{\alpha\in[\sigma_1,\sigma_2]}
		\left\{
		\alpha\partial_{x_ix_i}u_i(\boldsymbol{x})
		\right\}
		\quad\text{for a.e. }\boldsymbol{x}\in\Omega.
		\]
		Finally, for every $\varphi\in L_2(\Omega)$,
		the uniform boundedness of the regularized coefficients
		and the strong convergence of the second derivatives yield
		\[
		\lim_{\varepsilon\to0}
		\int_\Omega
		a_{i,\varepsilon}[u_{i,\varepsilon}]
		\partial_{x_ix_i}(u_{j,\varepsilon}-u_j)
		\varphi\,\mathrm{d}\boldsymbol{x}
		=0.
		\]
		Moreover, since
		$\partial_{x_ix_i}u_j\,\varphi\in L_1(\Omega)$,
		the weak-$*$ convergence of the regularized coefficients
		implies that
		\[
		\lim_{\varepsilon\to0}
		\int_\Omega
		\left(a_{i,\varepsilon}[u_{i,\varepsilon}]-\bar a_i\right)
		\partial_{x_ix_i}u_j
		\varphi\,\mathrm{d}\boldsymbol{x}
		=0.
		\]
		Consequently,
		$a_{i,\varepsilon}[u_{i,\varepsilon}]
		\partial_{x_ix_i}u_{j,\varepsilon}
		\rightharpoonup
		\bar a_i\partial_{x_ix_i}u_j$
		weakly in $L_2(\Omega)$ for each $i,j=1,\dots,d$.
		Combining this with the strong convergence of
		$c_j u_{j,\varepsilon}$ to $c_j u_j$ in $L_2(\Omega)$
		and passing to the limit
		in~\eqref{coupled-HJB-regularized} yields
		$F_j[\boldsymbol{u}]-c_j u_j=f_j$
		a.e.\ in $\Omega$ for $j=1,\dots,d$.
	\end{proof}
	To establish additional regularity of limit solutions,
	we derive a uniform a priori estimate for the family
	of regularized solutions
	$\{\boldsymbol{u}_{\varepsilon}\}_{\varepsilon>0}$
	in $(W_2)^d$.
	\begin{lemma}[uniform a priori $W^2_2$ estimate for the regularized system]
		\label{lem:a-priori-estimate-regularized-system}
		Let
		$\boldsymbol{u}_{\varepsilon}
		:=(u_{1,\varepsilon},\dots,u_{d,\varepsilon})\in(W_p)^d$
		be a solution to the regularized
		system~\eqref{coupled-HJB-regularized} with
		$\boldsymbol{f}:=(f_1,\dots,f_d)\in(L_p(\Omega))^d$.
		Suppose that Assumption~\ref{assum:cordes-condition} holds
		and that $\Omega$ is convex.
		Then there exists a constant
		\[
		C=C\bigl(
		\Omega,\sigma_1,\sigma_2,\lambda,p,
		\|\boldsymbol{c}\|_{L_\infty(\Omega)}
		\bigr)>0,
		\]
		independent of $\varepsilon$, such that
		\begin{equation*}
			\|\boldsymbol{u}_{\varepsilon}\|_{W^2_2(\Omega)}
			\leq
			C\|\boldsymbol{f}\|_{L_p(\Omega)}
			\qquad\text{for all }\varepsilon>0.
		\end{equation*}
	\end{lemma}
	\begin{proof}
		For each $j=1,\dots,d$, the corresponding regularized
		equation reads
		\[
		\mathcal L^{\boldsymbol{a}_\varepsilon[
			\boldsymbol{u}_{\varepsilon}]}
		u_{j,\varepsilon}
		=
		f_j+c_j u_{j,\varepsilon}
		\quad\text{in }\Omega.
		\]
	By Assumption~\ref{assum:cordes-condition} and
	\cite[Theorem~3]{Smears-Suli}, we obtain
		\begin{equation*}
			\|u_{j,\varepsilon}\|_{W^2_2(\Omega)}
			\leq
			C\Bigl(
			\|f_j\|_{L_2(\Omega)}
			+
			\|c_j u_{j,\varepsilon}\|_{L_2(\Omega)}
			\Bigr),
		\end{equation*}
		where $C=C(\Omega,\sigma_1,\sigma_2,\lambda)$.
		Furthermore, by Lemma~\ref{lem:ABP-estimate},
		\[
		\|c_j u_{j,\varepsilon}\|_{L_2(\Omega)}
		\leq
		|\Omega|^{1/2}
		C_{\ref{ineq:ABP-estimate}}
		\|c_j\|_{L_\infty(\Omega)}
		\|f_j\|_{L_p(\Omega)}.
		\]
		Substituting this estimate into the preceding bound, using the continuous embedding
		$L_p(\Omega)\hookrightarrow L_2(\Omega)$ 
		for $p\geq2$, and combining the resulting estimates for $j=1,\dots,d$, we obtain the desired result.
	\end{proof}
	Let Assumption~\ref{assum:cordes-condition} hold and suppose that
	$\Omega$ is convex. Let $\boldsymbol{u}$ be a limit solution of
	the coupled HJB system~\eqref{coupled-HJB-main}, and let
	$\{\boldsymbol{u}_{\varepsilon}\}_{\varepsilon}$ be a corresponding
	subsequence of solutions to the regularized
	system~\eqref{coupled-HJB-regularized} converging to
	$\boldsymbol{u}$ in $(C(\overline{\Omega}))^d$.
	By Lemma~\ref{lem:a-priori-estimate-regularized-system},
	this subsequence is uniformly bounded in $(W_2)^d$.
	Hence, by the reflexivity of $(W_2)^d$, there exist
	a further subsequence, not relabeled,
	and $\bar{\boldsymbol{u}}\in(W_2)^d$ such that
	$
	\boldsymbol{u}_{\varepsilon}
	\rightharpoonup\bar{\boldsymbol{u}}
	\quad\text{weakly in }(W_2)^d.
	$
	Since the same subsequence converges uniformly to
	$\boldsymbol{u}$, the uniqueness of the weak limit in
	$(L_2(\Omega))^d$ implies that
	$\bar{\boldsymbol{u}}=\boldsymbol{u}$.
	This yields the following result.
	\begin{coro}[$W^2_2$-regularity of limit solutions]
		\label{rem:W2-regularity-limit-solution}
		Let Assumption~\ref{assum:cordes-condition} hold and suppose
		that $\Omega$ is convex.
		Then every limit solution $\boldsymbol{u}$ of the coupled
		HJB system~\eqref{coupled-HJB-main} belongs to $(W_2)^d$.
	\end{coro}

	\begin{remark}[Relaxing the $C^{1,1}$ domain assumption for $d\leq3$]
	Suppose that $d\in\{2,3\}$, $\boldsymbol{c}=\boldsymbol{0}$, and Assumption~\ref{assum:cordes-condition} holds.
	Then the $C^{1,1}$ regularity assumption on $\Omega$
	can be relaxed by requiring only that $\Omega$
	be a bounded convex domain.
	\\
	In this setting, the well-posedness result in
	\cite[Theorem~3]{Smears-Suli} replaces
	Proposition~\ref{lem:well-posedness-linear-equation-smooth-coefficients}.
	Together with the corresponding stability estimate with
	respect to the coefficients, this result allows the
	application of Schaefer's fixed-point theorem to establish
	the existence of solutions to the regularized
	system~\eqref{coupled-HJB-regularized} with $p=q=2$.
	Furthermore, the regularized solutions satisfy a uniform
	a priori estimate in $(W_2)^d$, independent of the
	regularization parameter $\varepsilon$.
	Since $p=2$ satisfies $p>d/2$ for $d\leq3$,
	the Sobolev embedding
	$
	W^2_2(\Omega)\hookrightarrow C^{0,\alpha}(\overline{\Omega})
	$
	holds for some $\alpha\in(0,1)$.
	Consequently, the family of regularized solutions is uniformly
	bounded and equicontinuous in $(C(\overline{\Omega}))^d$.
	By the Arzelà--Ascoli theorem, there exists a uniformly
	convergent subsequence whose limit is a limit solution of the
	coupled HJB system~\eqref{coupled-HJB-main}.
	Moreover, the uniform $W^2_2$ estimate, together with weak
	compactness, implies that this limit solution belongs to $(W_2)^d$.
	
	For $d\geq4$, however, the exponent $p=2$ no longer satisfies
	$p>d/2$. Hence, the $W^2_2$ regularity provided by
	\cite[Theorem~3]{Smears-Suli} is insufficient for the preceding
	compactness argument, and this approach cannot be directly
	extended to higher dimensions.
	\end{remark}
	
	\section{Analysis of the time-dependent system}
	\label{sec:Time-dependent-HJB-systems}
	
	In this section, we extend the analysis of the stationary
	system to the time-dependent setting using the corresponding
	parabolic well-posedness, ABP, and Hölder continuity estimates.
	As in the stationary setting, we absorb the factor $1/2$
	and the square into the diffusion coefficients.
	By reversing time and employing the lifting argument
	described in Section~\ref{sec:Stationary-model-regularization},
	the approximate terminal-value problem can be treated
	within the framework of homogeneous initial and lateral
	boundary conditions for every fixed $\delta>0$.

	Let $\Omega$ be as before, and fix a final time $T>0$.
	Define the space-time cylinder
	$
	Q_T:=\Omega\times(0,T],
	$
	and its lateral boundary
	$
	S_T:=\partial\Omega\times(0,T].
	$
	
	For $1\le q,r<\infty$, we denote by
	$L_{q,r}(Q_T)$ the space of measurable functions
	on $Q_T$ for which the following norm is finite:
	\[
	\|v\|_{L_{q,r}(Q_T)}
	:=
	\left(
	\int_0^T
	\left(
	\int_\Omega |v(\boldsymbol{x},t)|^q\,dx
	\right)^{r/q}
	dt
	\right)^{1/r}.
	\]
	When $q=r$, we simply write $L_q(Q_T):=L_{q,q}(Q_T)$.
	We also use the standard space $L_\infty(Q_T)$
	of essentially bounded measurable functions.
	Furthermore, for $1\le q \leq \infty$, we define the anisotropic Sobolev space 
	\[
	W^{2,1}_q(Q_T):=
	\left\{
	v \in L_q\left( 0, T; W^2_q(\Omega) \right), 
	\quad
	\partial_t v \in L_q(Q_T)  
	\right\} .
	\]
	This space is equipped with the norm
	\[
	\|v\|_{W^{2,1}_q(Q_T)}
	:=
	\|v\|_{L_q(0,T;W^2_q(\Omega))}
	+
	\|\partial_t v\|_{L_q(Q_T)}.
	\]
	We use the parabolic metric
	\[
	d_p\bigl((\boldsymbol{x},t),(\boldsymbol{y},s)\bigr)
	:=
	|\boldsymbol{x}-\boldsymbol{y}|
	+
	|t-s|^{1/2}.
	\]
	We define
	\[
	W_{T,\bar p}
	:=
	\left\{
	v\in W_{\bar p}^{2,1}(Q_T):
	v|_{S_T}=0,\;
	v|_{t=0}=0
	\right\},
	\]
	where $\bar p\in\mathbb N$ satisfies $\bar p>(d+2)/2$.
	
	We now consider the time-dependent coupled HJB system
	\begin{equation}
		\label{coupled-HJB-main-parabolic}
		\begin{gathered}
			\partial_tu_j-F_j[\boldsymbol{u}]+c_ju_j=f_j
			\quad\text{in }Q_T,\\
			u_j|_{t=0}=0
			\quad\text{in }\Omega,
			\qquad
			u_j=0
			\quad\text{on }S_T,
		\end{gathered}
		\qquad j=1,\dots,d.
	\end{equation}
	where
		$
		a_i[v](\boldsymbol{x},t)
		\in
		\operatorname*{arg\,max}_{\alpha\in[\sigma_1,\sigma_2]}
		\left\lbrace 
		\alpha\,
		\partial_{x_i x_i}v(\boldsymbol{x},t)
		\right\rbrace 
		$, 
	$\boldsymbol{c} \in \left( L_{\infty}(Q_T) \right)^d $ with $\boldsymbol{c}\geq \boldsymbol{0}$,
	and
	$\boldsymbol f\in(L_{\bar p}(Q_T))^d$.
	As in the stationary setting, we introduce the
	corresponding regularized system
	\begin{equation}
		\label{coupled-HJB-regularized-parabolic}
		\begin{gathered}
			\partial_tu_{j,\varepsilon}
			-F_{j,\varepsilon}[\boldsymbol{u}_{\varepsilon}]
			+c_ju_{j,\varepsilon}=f_j
			\quad\text{in }Q_T,\\
			u_{j,\varepsilon}|_{t=0}=0
			\quad\text{in }\Omega,
			\qquad
			u_{j,\varepsilon}=0
			\quad\text{on }S_T,
		\end{gathered}
		\qquad j=1,\dots,d.
	\end{equation}
	where the regularized coefficients
	$a_{i,\varepsilon}:W^{2,1}_{\bar p}(Q_T)
	\to C(\overline{Q}_T)$
	are assumed to satisfy the parabolic counterparts
	of the properties stated in the stationary case.
	\begin{prop}[well-posedness of linear parabolic equations {\cite[Chapter IV, Theorem~9.1]{ladyzhenskai1988linear}}]
		\label{lem:well-posedness-linear-equation-smooth-coefficients-parabolic}
		Let the diffusion coefficients $\boldsymbol{a}:=(a_1,\dots,a_d)$ belong to $(C(\overline{Q}_T))^d$, with modulus of continuity
		$\boldsymbol{\omega}_T[\boldsymbol a]$ defined with respect to the parabolic metric, and satisfy
		\[
		\sigma_1\leq a_i(\boldsymbol{x},t)\leq\sigma_2,
		\qquad
		\text{for a.e. }(\boldsymbol{x},t)\in Q_T,
		\qquad i=1,\dots,d.
		\]
		Let $c\in L_\infty(Q_T)$ with $c\ge0$ a.e.,  
		$f\in L_q(Q_T)$, $u_0\in W_q^{2-2/q}(\Omega)$, and 
		$g\in W_q^{2-1/q,\,1-1/(2q)}(S_T)$, where $3/2<q<\infty$. 
		Suppose that the compatibility condition
		$u_0|_{\partial\Omega}=g(\cdot,0)$ holds
		in the trace sense.
		Then the problem
		\[
		\partial_tu
		-
		\mathcal L^{\boldsymbol a}u
		+
		cu
		=
		f
		\quad\text{in }Q_T,
		\qquad
		u|_{t=0}=u_0,
		\qquad
		u|_{S_T}=g,
		\]
		admits a unique solution
		$u\in W_q^{2,1}(Q_T)$.
		Moreover,
		\begin{equation}
			\label{ineq:stability-solution-continuous-coefficients-parabolic}
			\|u\|_{W_q^{2,1}(Q_T)}
			\le
			C_{\ref{ineq:stability-solution-continuous-coefficients-parabolic}}
			\left(
			\|f\|_{L_q(Q_T)}
			+
			\|g\|_{W_q^{2-1/q,\,1-1/(2q)}(S_T)}
			+
			\|u_0\|_{W_q^{2-2/q}(\Omega)}
			\right),
		\end{equation}
		where $C_{\ref{ineq:stability-solution-continuous-coefficients-parabolic}}
		(\Omega,T,q,\sigma_1,\sigma_2,
		\|c\|_{L_\infty(Q_T)},
		\boldsymbol{\omega}_T[\boldsymbol a])>0$.
	\end{prop}
	Using Proposition~\ref{lem:well-posedness-linear-equation-smooth-coefficients-parabolic}
	and applying Schaefer's fixed-point theorem as in the
	stationary case, we conclude that, for every $\varepsilon>0$,
	the regularized system~\eqref{coupled-HJB-regularized-parabolic}
	admits a solution $\boldsymbol u_\varepsilon\in(W_{T,\bar p})^d$.
	
	Assume now that the regularized time-dependent diffusion
	coefficients satisfy the Cordes condition from
	Assumption~\ref{assum:cordes-condition} for a.e.\
	$(\boldsymbol{x},t)\in Q_T$, uniformly in $\varepsilon$.
	The parabolic ABP and global Hölder continuity estimates
	in Lemmas~\ref{corollary:ABP-estimate-paper-parabolic}
	and~\ref{lemm:global-Holder-parabolic} imply that the family
	of regularized solutions
	$\{\boldsymbol u_\varepsilon\}_{\varepsilon>0}$
	is uniformly bounded and equicontinuous in
	$(C(\overline{Q}_T))^d$. 
	As in the stationary case, we introduce the notion of a limit solution for the time-dependent system.
	\begin{definition}[time-dependent limit solution]
		A function
		$
		\boldsymbol u
		\in
		(C(\overline{Q}_T))^d
		$
		is called a limit solution of
		system~\eqref{coupled-HJB-main-parabolic}
		if there exists a subsequence,
		not relabeled,
		of solutions to the regularized
		system~\eqref{coupled-HJB-regularized-parabolic}
		such that
		$
		\lim_{\varepsilon\to0}
		\|
		\boldsymbol u_\varepsilon
		-
		\boldsymbol u
		\|_{C(\overline{Q}_T)}
		=
		0
		$.
	\end{definition}

	\begin{theorem}[existence of a time-dependent limit solution]
		Under the preceding assumptions, the time-dependent coupled HJB system~\eqref{coupled-HJB-main-parabolic} admits a limit solution.
	\end{theorem}
	\begin{proof}
		By Lemmas~\ref{corollary:ABP-estimate-paper-parabolic}
		and~\ref{lemm:global-Holder-parabolic}, the family of
		regularized solutions
		$\{\boldsymbol u_\varepsilon\}_{\varepsilon>0}$
		is uniformly bounded and equicontinuous in
		$(C(\overline{Q}_T))^d$.
		Hence, by the Arzelà--Ascoli theorem, there exists
		a uniformly convergent subsequence as $\varepsilon\to0$.
		Its limit is a limit solution of
		system~\eqref{coupled-HJB-main-parabolic}.
	\end{proof}
\begin{remark}
	\label{rem:cordes-condition-parabolic}
	As in the stationary case
	(see Remark~\ref{rem:relaxing-cordes-condition}),
	the parabolic ABP and Hölder continuity estimates
	for $\bar p\geq d+1$ can be obtained without
	imposing the Cordes condition \cite{N_V_Krylov_1981}.
	To allow for lower regularity of the right-hand side, namely $(d+2)/2<\bar p<d+1$, it is sufficient to impose the Cordes condition from Assumption~\ref{assum:cordes-condition} for a.e. $(\boldsymbol{x},t)\in Q_T$.
	However, to establish additional regularity of limit
	solutions in $(W_{T,2})^d$ by the same weak compactness
	argument as in Corollary~\ref{rem:W2-regularity-limit-solution},
	a uniform a priori estimate in $(W_{T,2})^d$,
	analogous to that in
	Lemma~\ref{lem:a-priori-estimate-regularized-system},
	is required.
	For this purpose, the following parabolic Cordes
	condition \cite[Section 1.6.1]{maugeri2000elliptic} can be imposed on the regularized coefficients:
	there exists $\lambda\in(0,1]$, independent of $\varepsilon$,
	such that, for every
	$\boldsymbol v\in(W^{2,1}_{\bar p}(Q_T))^d$,
	\begin{equation}
		\label{ineq:Cordes-condition-parabolic}
		\frac{
			\sum_{i=1}^{d}
			\left(
			a_{i,\varepsilon}[v_i](\boldsymbol{x},t)
			\right)^2+1
		}{
			\left(
			\sum_{i=1}^{d}
			a_{i,\varepsilon}[v_i](\boldsymbol{x},t)+1
			\right)^2
		}
		\leq
		\frac{1}{d+\lambda}
		\quad
		\text{for a.e. }(\boldsymbol{x},t)\in Q_T.
	\end{equation}
\end{remark}
\begin{remark}[Approximation of the terminal data]
	By reversing time and undoing the lifting, we obtain the existence of a limit solution to the approximate terminal-value problem~\eqref{eq:game-approximate-terminal-system} for each fixed $\delta\in(0,T)$.
	Since the original terminal data are discontinuous, the estimates obtained through the lifting argument are, in general, not uniform in $\delta$.
	The question of whether the corresponding limit solutions converge as $\delta\to0^+$ is left open.
	In the two-player case ($d=2$), the explicit solution satisfies~\eqref{eq:game-approximate-terminal-system} for every $\delta\in(0,T)$, since it coincides with $\widehat g_j$ on $\partial\Omega\times[0,T-\delta]$ and on $\Omega\times\{T-\delta\}$.
\end{remark}

\section{Numerical simulation of diffusion control games}
\label{sec:numerical-diffusion-games}

In this section, we return to the original formulation of the diffusion control game~\eqref{eq:game-approximate-terminal-system}.
For a fixed $\delta\in(0,T)$, let $N\in\mathbb{N}$ be the number of time steps, $\Delta t:=(T-\delta)/N$, and $t_k:=k\Delta t$ for $k=0,\ldots,N$.
Applying an implicit Euler discretization to \eqref{eq:game-approximate-terminal-system}, starting from the terminal data $u_j^N=\widehat g_j(\cdot,T-\delta)$, we seek $\boldsymbol{u}^k:=(u_1^k,\ldots,u_d^k)$ at each time level $k=N-1,\ldots,0$ satisfying
\begin{equation}
	\label{eq:game-implicit-euler}
	\begin{gathered}
		-u_j^k
		+\frac{\Delta t}{2}
		\sum_{i=1}^d
		\bigl(a_i[u_i^k]\bigr)^2
		\partial_{x_ix_i}u_j^k
		=-u_j^{k+1}
		\quad\text{in }\Omega,
		\qquad
		u_j^k=\widehat g_j(\cdot,t_k)
		\quad\text{on }\partial\Omega,
	\end{gathered}
\end{equation}
for $j=1,\ldots,d$, where the controls $a_i[u_i^k]$ are determined according to \eqref{belong:argmax}.

To approximate the solution of the nonlinear system~\eqref{eq:game-implicit-euler}, we employ a Howard-type iteration \cite{Muller&Ito&Kunisch, Bokanowski&Maroso&Zidani}.
For fixed controls, the system reduces to $d$ decoupled linear elliptic equations, which are discretized using the least-squares gradient-recovery finite element method \cite{Gallistl,Lakkis-Mousavi}.
On a simplicial mesh $\mathcal{T}_h$ of $\Omega$, continuous piecewise linear finite elements are used for both the solution and the recovered gradient, and piecewise constant approximations for the controls.

At each time level $k$, given the control iterates $a_{i,h}^{k,\ell}$, $i=1,\ldots,d$, we define
\[
\boldsymbol{A}_h^{k,\ell}
:=
\operatorname{diag}
\left(
(a_{1,h}^{k,\ell})^2,\ldots,
(a_{d,h}^{k,\ell})^2
\right).
\]
For each $j=1,\ldots,d$, we compute the finite element approximation $(u_{j,h}^{k,\ell+1},\boldsymbol{g}_{j,h}^{k,\ell+1})$ of the linear problem
\begin{equation}
	\label{eq:game-linear-iteration}
	-u_j+\frac{\Delta t}{2}
	\boldsymbol{A}_h^{k,\ell}:D^2u_j
	=-u_{j,h}^{k+1}
	\quad\text{in }\Omega,
	\qquad
	u_j=\widehat g_j(\cdot,t_k)
	\quad\text{on }\partial\Omega.
\end{equation}
The controls are then updated according to
\begin{equation}
	\label{eq:game-control-update}
	a_{i,h}^{k,\ell+1}
	\in
	\operatorname*{argmax}_{\alpha\in[\sigma_1,\sigma_2]}
	\left\{
	\alpha^2\partial_{x_i}
	(\boldsymbol{g}_{i,h}^{k,\ell+1})_i
	\right\},
	\qquad i=1,\ldots,d.
\end{equation}
At each time level, we initialize the controls by $a_{i,h}^{k,0}=a_{i,h}^{k+1}$, where the terminal controls $a_{i,h}^N$ are obtained from the prescribed terminal data.
The iteration stops when the controls stabilize or the maximum number of iterations $L_{\max}$ is reached.
We denote the resulting approximations by $(u_{j,h}^k,\boldsymbol{g}_{j,h}^k,a_{j,h}^k)$.

For the regularized system, we follow the same procedure but replace the control update~\eqref{eq:game-control-update} with a discrete version of the regularization described in Appendix~\ref{exam:regularized-coefficients} for $q=2$.
Given a finite element approximation $(v_h,\boldsymbol{g}_h)$ of $(v,\nabla v)$, we approximate the second derivative $\partial_{x_ix_i}v$ by $\partial_{x_i}(\boldsymbol{g}_h)_i$ and use
\[
\mathcal{N}_h(v_h,\boldsymbol{g}_h)
:=
\left(
\|v_h\|_{L_2(\Omega)}^2
+
\|\boldsymbol{g}_h\|_{L_2(\Omega)}^2
+
\|D\boldsymbol{g}_h\|_{L_2(\Omega)}^2
\right)^{1/2}
\]
as an approximation of $\|v\|_{W^2_2(\Omega)}$.
To compute the convolution with the mollifier, we use numerical quadrature after the change of variables $\boldsymbol{y}=\boldsymbol{x}-\varepsilon\boldsymbol{z}$.
The recovered second derivatives are extended outside $\Omega$ by taking their values at the nearest boundary points.
We denote the resulting discrete mollification operator by $\mathcal{M}_{\varepsilon,h}$ and update the regularized controls according to
\begin{equation}
	\label{eq:game-regularized-update}
	\begin{aligned}
		a_{i,\varepsilon,h}^{k,\ell+1}
		={}&\sigma_1+
		\frac{\sigma_2-\sigma_1}{2}
		\left[
		1+\tanh\left(
		\frac{
			\mathcal{M}_{\varepsilon,h}
			\bigl(
			\partial_{x_i}
			(\boldsymbol{g}_{i,\varepsilon,h}^{k,\ell+1})_i
			\bigr)
		}{
			\varepsilon
			\bigl(
			\mathcal{N}_h(
			u_{i,\varepsilon,h}^{k,\ell+1},
			\boldsymbol{g}_{i,\varepsilon,h}^{k,\ell+1}
			)+C_{\ref{oper:convolution-scaled}}
			\bigr)
		}
		\right)
		\right],
	\end{aligned}
\end{equation}
for $i=1,\ldots,d$.
The regularized controls are evaluated at the barycenters of the mesh elements,
which yields piecewise constant approximations.
Their stabilization is checked using the criterion
\[
\max_{1\leq i\leq d}
\|a_{i,\varepsilon,h}^{k,\ell+1}
-a_{i,\varepsilon,h}^{k,\ell}\|_{L_\infty(\Omega)}
\leq \mathrm{TOL}.
\]

Algorithm~\ref{alg:game-implicit-Howard} summarizes the numerical procedure for both systems. For simplicity, we omit the dependence on $\varepsilon$ in the notation.

\begin{algorithm}[htbp]
	\caption{Implicit Euler discretization with Howard-type iteration}
	\label{alg:game-implicit-Howard}
	\begin{algorithmic}[1]
		\Require $\delta$, $N$, $\mathcal{T}_h$, $L_{\max}$, $\mathrm{TOL}$, and, for the regularized system, $\varepsilon$.
		\State Set $\Delta t=(T-\delta)/N$ and $t_k=k\Delta t$, $k=0,\ldots,N$.
		\State Initialize $u_{j,h}^N$ and $a_{j,h}^N$ from the terminal data, $j=1,\ldots,d$.
		\For{$k=N-1,\ldots,0$}
		\State Initialize the solution and control iterates.
		\State Set $L_k=L_{\max}$.
		\For{$\ell=0,\ldots,L_{\max}-1$}
		\State Construct the diffusion matrix $\boldsymbol{A}_h^{k,\ell}$.
		\State Compute $(u_{j,h}^{k,\ell+1}, \boldsymbol{g}_{j,h}^{k,\ell+1})$, $j=1,\ldots,d$, by applying the least-squares gradient-recovery method to \eqref{eq:game-linear-iteration}.
		\State Update the controls according to \eqref{eq:game-control-update} or \eqref{eq:game-regularized-update}.
		\If{the stopping criterion is satisfied}
		\State Set $L_k=\ell+1$ and
		\textbf{break}.
		\EndIf
		\EndFor
		\State Set $(u_{j,h}^k,\boldsymbol{g}_{j,h}^k,a_{j,h}^k)
		:=
		(u_{j,h}^{k,L_k},
		\boldsymbol{g}_{j,h}^{k,L_k},
		a_{j,h}^{k,L_k})$,
		$j=1,\ldots,d$.
		\EndFor
		\State \Return
		$(u_{j,h}^k,\boldsymbol{g}_{j,h}^k,a_{j,h}^k)$
		for $j=1,\ldots,d$ and $k=0,\ldots,N-1$.
	\end{algorithmic}
\end{algorithm}

The numerical experiments are performed for two- and three-player games ($d=2,3$) on $\Omega=(-2,2)^d$, with $T=1$ and $\sigma_1=1$.
The values of $\sigma_2$ are chosen such that both the elliptic and parabolic Cordes conditions are satisfied uniformly over all admissible controls.
The boundary and terminal data are given by \eqref{eq:game-approximate-terminal-system}.
For the two-player game, we use the explicit expression for $\widehat g_j$ derived in Section~\ref{subsec:controlgame}.
For the three-player game, we approximate the integral in \eqref{eq:game-artificial-boundary} using Gauss--Hermite quadrature.

In all experiments, we use $L_{\max}=10$, $\mathrm{TOL}=5\times10^{-6}$, and $C_{\ref{oper:convolution-scaled}}=0.05$.
For the original system, we leave the control unchanged if the absolute value of the corresponding recovered diagonal second derivative is less than $10^{-10}$.
Since all results are reported at $t=0$, we write
\[
u_{j,h}:=u_{j,h}^0,
\qquad
\boldsymbol{g}_{j,h}:=\boldsymbol{g}_{j,h}^0,
\qquad
a_{j,h}:=a_{j,h}^0,
\]
with analogous notation for the regularized approximations.
All computations are performed using FEniCS (version 2019.1.0) \cite{LoggMardalWells2012}.

\subsection{Numerical approximation of optimal controls}
\label{subsec:numerical-optimal-controls}

We first consider the optimal controls for the two-player game and compare the numerical results with the explicit solution derived in Section~\ref{subsec:controlgame}.
We then consider the three-player game, for which no explicit solution is known to us.
In the figures, blue and yellow represent the control values $\sigma_1$ and $\sigma_2$, respectively.

For the two-player game, we set $\delta=0.1$, $\Delta t=0.01$, $h=0.05\sqrt{2}$, and $\sigma_2=1.9$.
We plot the computed controls $a_{1,h}$ and $a_{2,h}$ as functions of the difference between the players' states. The results agree with the exact switching behavior: each player selects the lower diffusion coefficient when ahead and the higher one when behind.

We next consider the three-player game with $\delta=0.1$, $\Delta t=0.02$, $h=0.25\sqrt{3}$, and $\sigma_2\in\{1.2,1.4,1.6,1.9\}$.
Due to the symmetry of the game, we only present the computed control $a_{1,h}$ of the first player, plotted against the state differences $x_1-x_2$ and $x_1-x_3$.
We observe that, as $\sigma_2$ increases, the interface between the two control regions appears to move further into the first quadrant, reducing the region in which the first player chooses $\sigma_1$.
This suggests that, for larger values of $\sigma_2$, the first player needs a greater lead over the other players before switching to the lower diffusion coefficient.

\begin{figure}[tbhp]
	\centering
	\subfloat[\scriptsize Player 1
	]{\label{2p-player1-7-30-N-10}\includegraphics[scale=.44, ,trim={10mm 14mm 10mm 10mm},clip]{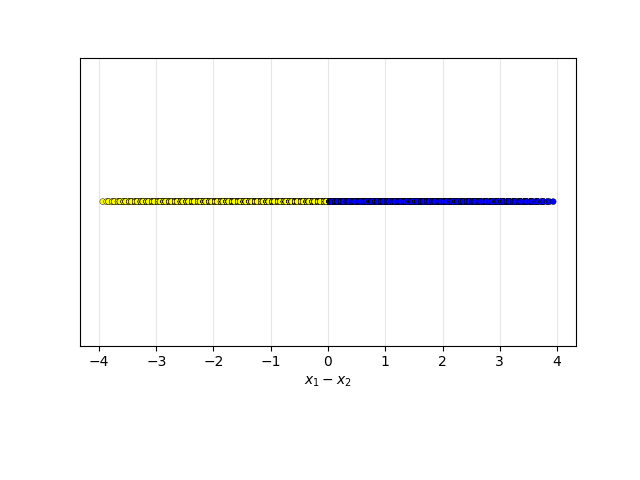}}
	\subfloat[\scriptsize Player 2 ]{\label{fig:2p-player2-7-30-N-10}\includegraphics[scale=.44, ,trim={10mm 14mm 10mm 10mm},clip]{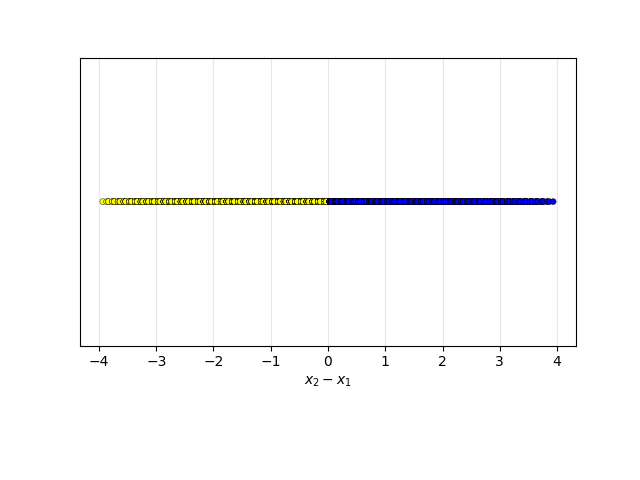}}
	\caption{Computed optimal control selections for the
		two-player game at $t=0$ with $\sigma_1=1$,
		$\sigma_2=1.9$, $\delta=0.1$, $h=0.1\sqrt{2}$,
		and $\Delta t=0.02$.
		Blue and yellow indicate the control values
		$\sigma_1$ and $\sigma_2$, respectively.}
	\label{fig:optimal-selection-2p}
\end{figure}

\begin{figure}[tbhp]
	\centering
	\subfloat[\scriptsize $\sigma_2=1.2$
	 ]{\label{fig:sigma2=1.2}\includegraphics[scale=.44, ,trim={26mm 20mm 26mm 14mm},clip]{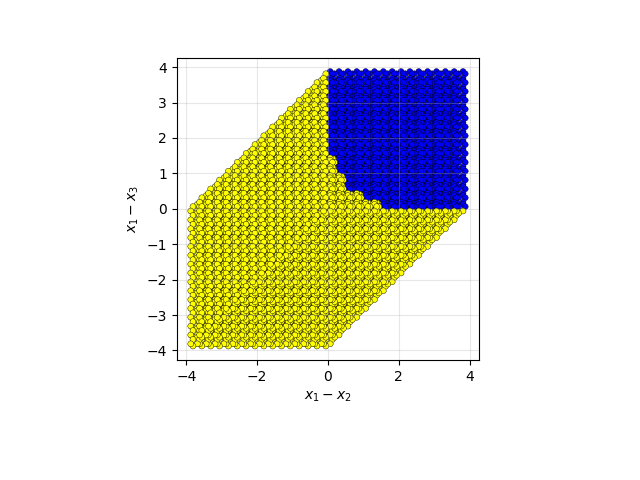}}
	\subfloat[\scriptsize $\sigma_2=1.4$
	]{\label{fig:sigma2=1.4}\includegraphics[scale=.44, ,trim={26mm 20mm 26mm 14mm},clip]{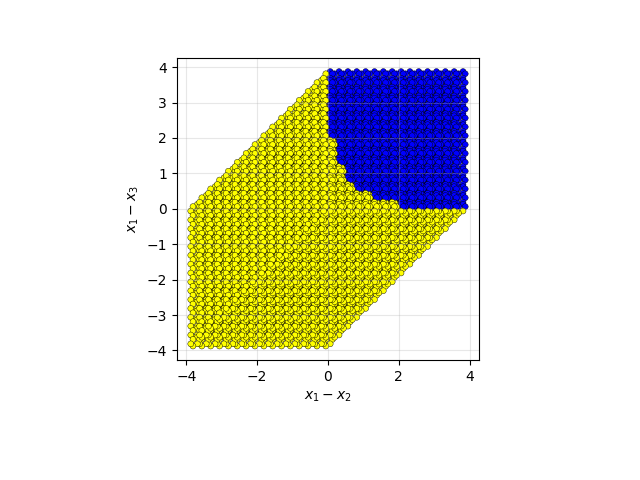}}
	\\
	\subfloat[\scriptsize $\sigma_2=1.6$
	]{\label{fig:sigma2=1.6}\includegraphics[scale=.44, ,trim={26mm 20mm 26mm 14mm},clip]{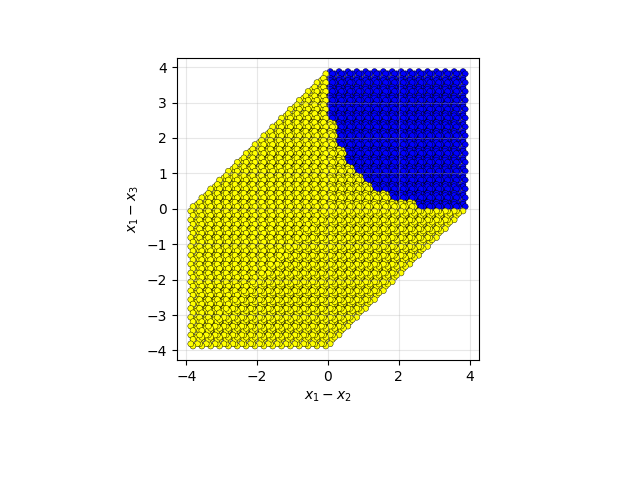}}
	\subfloat[\scriptsize $\sigma_2=1.9$ ]{\label{fig:sigma2=1.9}\includegraphics[scale=.44, ,trim={26mm 20mm 26mm 14mm},clip]{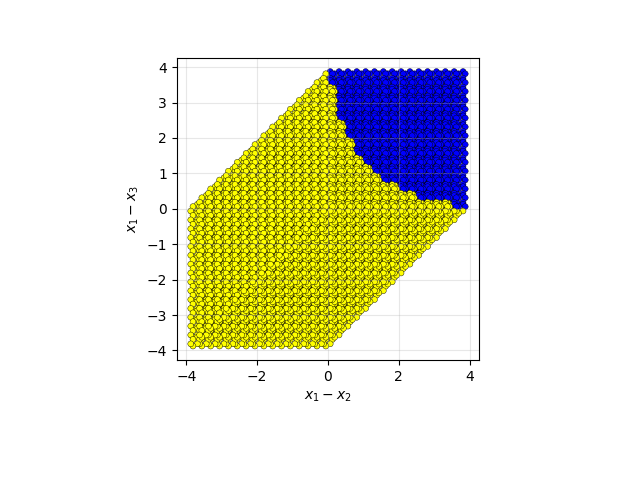}}
	\caption{Computed optimal control selections for the
		first player in the three-player game at $t=0$ for
		different values of $\sigma_2$, with $\sigma_1=1$,
		$\delta=0.1$, $h=0.25\sqrt{3}$, and $\Delta t=0.02$.
		Blue and yellow indicate the control values
		$\sigma_1$ and $\sigma_2$, respectively.}
	\label{fig:optimal-selection-3p}
\end{figure}

\subsection{Numerical investigation of strong convergence}
\label{subsec:numerical-strong-convergence}

Motivated by the preceding theoretical analysis, we investigate the strong convergence behavior of the numerical approximations.
We first examine the convergence of the approximations of the original system under simultaneous spatial and temporal refinement, together with the decay of the gradient-recovery error.
We then investigate the agreement between the regularized and original approximations as the regularization parameter $\varepsilon$ tends to zero.

For both the two- and three-player games, we set $\delta=0.1$ and $\sigma_2=1.9$.
We start with $N=5$ time steps and double their number at each uniform mesh refinement. 
Denoting the number of time steps on the mesh $\mathcal{T}_h$ by $N_h$, we have $\Delta t_h:=(T-\delta)/N_h$, so that $\Delta t_h\sim h$ as $h\to0$.
To investigate the strong convergence behavior of the numerical approximations, we introduce the quantities
\begin{equation*}
	E_1(h)
	:=
	\biggl(
	\sum_{j=1}^d
	\|u_{j,h}-u_{j,h/2}\|_{W^1_2(\Omega)}^2
	\biggr)^{1/2},
	E_2(h)
	:=
	\biggl(
	\sum_{j=1}^d
	\|\boldsymbol{g}_{j,h}-\boldsymbol{g}_{j,h/2}\|_{W^1_2(\Omega)}^2
	\biggr)^{1/2}.
\end{equation*}
The corresponding experimental orders of convergence are computed as
\[
\mathrm{EOC}_i(h)
:=
\frac{\log(E_i(2h)/E_i(h))}{\log 2},
\qquad i=1,2,3.
\]
We also measure the difference between the gradients of the computed solutions and the recovered gradients by
\begin{equation*}
	E_3(h)
	:=
	\biggl(
	\sum_{j=1}^d
	\|\nabla u_{j,h}-\boldsymbol{g}_{j,h}\|_{L_2(\Omega)}^2
	\biggr)^{1/2}.
\end{equation*}
The relevance of this quantity is that if $u_{j,h}$ and $\boldsymbol{g}_{j,h}$ converge strongly in $W^1_2(\Omega)$ respectively to $u_j$ and $\boldsymbol{g}_j$, and $\lim_{h\to0}E_3(h)=0$, then $\boldsymbol{g}_j=\nabla u_j$.
Consequently, $u_j\in W^2_2(\Omega)$ and
\begin{equation*}
	\label{eq:strong-convergence-recovered-Hessian}
	\lim_{h\to0}
	\|D\boldsymbol{g}_{j,h}-D^2u_j\|_{L_2(\Omega)}
	=0,
	\qquad j=1,\ldots,d.
\end{equation*}

We next investigate the dependence of the numerical approximations on the regularization parameter $\varepsilon$.
To this end, we introduce the combined difference
\begin{equation}
	\label{eq:combined-error}
	E(\varepsilon,h)
	:=
	\left(
	\sum_{j=1}^d
	\left[
	\|u_{j,\varepsilon,h}-u_{j,h}\|_{W^1_2(\Omega)}^2
	+
	\|\boldsymbol{g}_{j,\varepsilon,h}
	-\boldsymbol{g}_{j,h}\|_{W^1_2(\Omega)}^2
	\right]
	\right)^{1/2}.
\end{equation}
For each mesh size $h$, we compute $E(\varepsilon,h)$ for decreasing values of $\varepsilon$, using the same temporal discretization for the regularized and original systems.

The quantities introduced above are motivated by Theorem~\ref{lem:strong-solvability-particular-regularization}, which shows that a limit solution is a strong solution of the original system if the corresponding subsequence of regularized solutions converges strongly in $W^2_2(\Omega)$.
The argument in its proof also extends to the time-discrete system~\eqref{eq:game-implicit-euler}, provided that such strong convergence holds at every nonterminal time level.
In this case, the weak-$*$ convergence argument is applied to the squared regularized coefficients.

We use the quantities $E_1(h)$, $E_2(h)$, and $E_3(h)$, together with $E(\varepsilon,h)$, to investigate numerically the strong convergence assumption of this lemma.

The results for the two- and three-player games are reported in Tables~\ref{tab:main-system} and~\ref{tab:main-system-3d}, respectively.
In both cases, all three quantities exhibit approximately first-order convergence under simultaneous spatial and temporal refinement.

\begin{table}[htbp]
	\centering
	\caption{Convergence behavior under simultaneous spatial and temporal refinement for the two-player game with $\sigma_1=1$, $\sigma_2=1.9$, and $\delta=0.1$.}
	\label{tab:main-system}
	\begin{tabular}{cccccccc}
		\toprule
		$h$ & $\Delta t_h$ & $E_1(h)$ & EOC
		& $E_2(h)$ & EOC & $E_3(h)$ & EOC \\
		\midrule
		$0.4\sqrt{2}$  & $0.18$   & $3.7441\mathrm{e}{-2}$ & --   & $5.1755\mathrm{e}{-2}$ & --   & $3.7120\mathrm{e}{-2}$ & --   \\
		$0.2\sqrt{2}$  & $0.09$   & $1.8549\mathrm{e}{-2}$ & 1.01 & $2.5297\mathrm{e}{-2}$ & 1.03 & $1.7962\mathrm{e}{-2}$ & 1.05 \\
		$0.1\sqrt{2}$  & $0.045$  & $9.1693\mathrm{e}{-3}$ & 1.02 & $1.2384\mathrm{e}{-2}$ & 1.03 & $8.8631\mathrm{e}{-3}$ & 1.02 \\
		$0.05\sqrt{2}$ & $0.0225$ & -- & -- & -- & -- & $4.4065\mathrm{e}{-3}$ & 1.01 \\
		\bottomrule
	\end{tabular}
\end{table}

\begin{table}[htbp]
	\centering
	\caption{Convergence behavior under simultaneous spatial and temporal refinement for the three-player game with $\sigma_1=1$, $\sigma_2=1.9$, and $\delta=0.1$.}
	\label{tab:main-system-3d}
	\begin{tabular}{cccccccc}
		\toprule
		$h$ & $\Delta t_h$ & $E_1(h)$ & EOC
		& $E_2(h)$ & EOC & $E_3(h)$ & EOC \\
		\midrule
		$2\sqrt{3}$    & $0.18$   & $3.9673\mathrm{e}{-1}$ & --   & $3.3685\mathrm{e}{-1}$ & --   & $4.3064\mathrm{e}{-1}$ & --   \\
		$\sqrt{3}$     & $0.09$   & $2.0827\mathrm{e}{-1}$ & 0.93 & $1.7104\mathrm{e}{-1}$ & 0.98 & $2.3642\mathrm{e}{-1}$ & 0.87 \\
		$0.5\sqrt{3}$  & $0.045$  & $1.0580\mathrm{e}{-1}$ & 0.98 & $8.9547\mathrm{e}{-2}$ & 0.93 & $1.2148\mathrm{e}{-1}$ & 0.96 \\
		$0.25\sqrt{3}$ & $0.0225$ & -- & -- & -- & -- & $6.1264\mathrm{e}{-2}$ & 0.99 \\
		\bottomrule
	\end{tabular}
\end{table}

We now examine how $E(\varepsilon,h)$ behaves as $\varepsilon$ decreases.
The results for the two- and three-player games are reported in Tables~\ref{tab:e-h-2d} and~\ref{tab:e-h-3d}, respectively.
For a fixed mesh size and time step, we observe that $E(\varepsilon,h)$ generally decreases with $\varepsilon$.
For sufficiently small values of $\varepsilon$, the difference becomes very small, showing close agreement between the regularized and original approximations.

\begin{table}[htbp]
	\centering
	\caption{Combined difference $E(\varepsilon,h)$ between the regularized and original approximations for the two-player game with $\sigma_1=1$, $\sigma_2=1.9$, and $\delta=0.1$.}
	\label{tab:e-h-2d}
	\begin{tabular}{ccccc}
		\toprule
		& \multicolumn{4}{c}{$h$} \\
		\cmidrule(lr){2-5}
		$\varepsilon$
		& $0.4\sqrt{2}$
		& $0.2\sqrt{2}$
		& $0.1\sqrt{2}$
		& $0.05\sqrt{2}$ \\
		\midrule
		$10^{-1}$ & $5.7690\mathrm{e}{-2}$  & $5.8758\mathrm{e}{-2}$  & $6.0735\mathrm{e}{-2}$  & $6.2509\mathrm{e}{-2}$  \\
		$10^{-2}$ & $6.2710\mathrm{e}{-3}$  & $6.1638\mathrm{e}{-3}$  & $6.1416\mathrm{e}{-3}$  & $6.2716\mathrm{e}{-3}$  \\
		$10^{-3}$ & $2.8190\mathrm{e}{-4}$  & $2.8976\mathrm{e}{-4}$  & $2.0382\mathrm{e}{-4}$  & $1.9753\mathrm{e}{-4}$  \\
		$10^{-4}$ & $1.5072\mathrm{e}{-11}$ & $4.3093\mathrm{e}{-7}$  & $5.4590\mathrm{e}{-6}$  & $1.1313\mathrm{e}{-5}$  \\
		$10^{-5}$ & $0$                    & $1.0257\mathrm{e}{-14}$ & $1.7076\mathrm{e}{-9}$  & $4.5474\mathrm{e}{-10}$ \\
		$10^{-6}$ & $0$                    & $0$                    & $4.3475\mathrm{e}{-11}$ & $5.6533\mathrm{e}{-11}$ \\
		\bottomrule
	\end{tabular}
\end{table}

\begin{table}[htbp]
	\centering
	\caption{Combined difference $E(\varepsilon,h)$ between the regularized and original approximations for the three-player game with $\sigma_1=1$, $\sigma_2=1.9$, and $\delta=0.1$.}
	\label{tab:e-h-3d}
	\begin{tabular}{cccc}
		\toprule
		& \multicolumn{3}{c}{$h$} \\
		\cmidrule(lr){2-4}
		$\varepsilon$
		& $2\sqrt{3}$
		& $\sqrt{3}$
		& $0.5\sqrt{3}$ \\
		\midrule
		$10^{-1}$ & $7.5197\mathrm{e}{-2}$  & $8.2787\mathrm{e}{-2}$ & $9.6200\mathrm{e}{-2}$  \\
		$10^{-2}$ & $9.7935\mathrm{e}{-3}$  & $8.8012\mathrm{e}{-3}$ & $8.4612\mathrm{e}{-3}$  \\
		$10^{-3}$ & $2.2482\mathrm{e}{-3}$  & $9.3623\mathrm{e}{-4}$ & $4.5258\mathrm{e}{-4}$  \\
		$10^{-4}$ & $4.0426\mathrm{e}{-3}$  & $1.8184\mathrm{e}{-4}$ & $2.5175\mathrm{e}{-4}$  \\
		$10^{-5}$ & $5.5700\mathrm{e}{-10}$ & $1.3510\mathrm{e}{-9}$ & $1.0153\mathrm{e}{-5}$  \\
		$10^{-6}$ & $1.8890\mathrm{e}{-15}$ & $0$                   & $4.1967\mathrm{e}{-12}$ \\
		\bottomrule
	\end{tabular}
\end{table}

\subsection{Dependence on the terminal-data approximation}
\label{subsec:numerical-terminal-approximation}

We finally investigate the dependence of the numerical approximations on the terminal-data approximation parameter $\delta$ introduced in \eqref{eq:game-approximate-terminal-system}.
To this end, we keep the mesh size and the time step fixed while decreasing $\delta$.
For both the two- and three-player games, we take $\sigma_2=1.9$, $\Delta t=0.00625$, and
\[
\delta\in
\{0.1,0.05,0.025,0.0125,0.00625\}.
\]
We use the mesh sizes $h=0.05\sqrt{2}$ and $h=0.5\sqrt{3}$ for the two- and three-player games, respectively.

To make the dependence on $\delta$ explicit, we denote the numerical solutions, recovered gradients, and computed controls at $t=0$ by $u_{j,\delta,h}$, $\boldsymbol{g}_{j,\delta,h}$, and $a_{j,\delta,h}$, respectively.
We measure the differences between the approximations obtained for $\delta$ and $\delta/2$ by
\begin{align*}
	E_4(\delta,h)
	&:=
	\biggl(
	\sum_{j=1}^d
	\|u_{j,\delta,h}-u_{j,\delta/2,h}\|_{W^1_2(\Omega)}^2
	\biggr)^{1/2},
	\\
	E_5(\delta,h)
	&:=
	\left(
	\sum_{j=1}^d
	\|\boldsymbol{g}_{j,\delta,h}
	-\boldsymbol{g}_{j,\delta/2,h}\|_{W^1_2(\Omega)}^2
	\right)^{1/2},
	\\
	E_6(\delta,h)
	&:=
	\left(
	\sum_{j=1}^d
	\|a_{j,\delta,h}-a_{j,\delta/2,h}\|_{L_2(\Omega)}^2
	\right)^{1/2}.
\end{align*}

The results for the two- and three-player games are reported in Tables~\ref{tab:terminal-approximation-2d} and~\ref{tab:terminal-approximation-3d}, respectively.
For the two-player game, we observe approximately first-order decay of $E_4(\delta,h)$ and $E_5(\delta,h)$ as $\delta$ decreases, but no clear decay of $E_6(\delta,h)$.
This may be due to the discontinuous dependence of the controls on the recovered second derivatives.

For the three-player game, the differences between the numerical solutions and between the recovered gradients are at the level of machine precision.
The computed controls are identical for all tested values of $\delta$.

\begin{table}[htbp]
	\centering
	\caption{Dependence on the terminal-data approximation parameter $\delta$ for the two-player game with $\sigma_1=1$, $\sigma_2=1.9$, $h=0.05\sqrt{2}$, and $\Delta t=0.00625$.}
	\label{tab:terminal-approximation-2d}
	\begin{tabular}{ccccc}
		\toprule
		$\delta$ & $N$ & $E_4(\delta,h)$
		& $E_5(\delta,h)$ & $E_6(\delta,h)$ \\
		\midrule
		$0.1$     & $144$ & $2.5545\mathrm{e}{-4}$ & $4.7743\mathrm{e}{-4}$ & $1.1023\mathrm{e}{-1}$ \\
		$0.05$    & $152$ & $1.3161\mathrm{e}{-4}$ & $2.4598\mathrm{e}{-4}$ & $0$ \\
		$0.025$   & $156$ & $6.5154\mathrm{e}{-5}$ & $1.2178\mathrm{e}{-4}$ & $6.3640\mathrm{e}{-2}$ \\
		$0.0125$  & $158$ & $3.0505\mathrm{e}{-5}$ & $5.6997\mathrm{e}{-5}$ & $6.3640\mathrm{e}{-2}$ \\
		$0.00625$ & $159$ & -- & -- & -- \\
		\bottomrule
	\end{tabular}
\end{table}


\begin{table}[htbp]
	\centering
	\caption{Dependence on the terminal-data approximation parameter $\delta$ for the three-player game with $\sigma_1=1$, $\sigma_2=1.9$, $h=0.5\sqrt{3}$, and $\Delta t=0.00625$.}
	\label{tab:terminal-approximation-3d}
	\begin{tabular}{ccccc}
		\toprule
		$\delta$ & $N$ & $E_4(\delta,h)$
		& $E_5(\delta,h)$ & $E_6(\delta,h)$ \\
		\midrule
		$0.1$     & $144$ & $4.5662\mathrm{e}{-15}$ & $7.9755\mathrm{e}{-15}$ & $0$ \\
		$0.05$    & $152$ & $4.2326\mathrm{e}{-15}$ & $6.8250\mathrm{e}{-15}$ & $0$ \\
		$0.025$   & $156$ & $4.4796\mathrm{e}{-15}$ & $7.2620\mathrm{e}{-15}$ & $0$ \\
		$0.0125$  & $158$ & $4.4026\mathrm{e}{-15}$ & $7.2745\mathrm{e}{-15}$ & $0$ \\
		$0.00625$ & $159$ & -- & -- & -- \\
		\bottomrule
	\end{tabular}
\end{table}

Overall, the numerical results provide evidence of strong convergence in connection with the preceding theoretical analysis.
They also illustrate the behavior of the computed optimal controls and show how the numerical solutions are affected by the approximation of the terminal data.

	\appendix
		
	\section{A priori estimates}
	\label{apx:apriori}

	Throughout this appendix, we assume that $\Omega$ is a bounded domain satisfying a uniform exterior sphere condition. This assumption holds, in particular, if $\Omega$ is either a bounded domain of class $C^{1,1}$ or a bounded convex domain.
	We first present ABP and Hölder continuity estimates in the elliptic setting based on the results of \cite{kuo2007new}. 
	We then derive the corresponding parabolic estimates using the results of \cite{kuo2008maximum}.
	
	\subsection{Elliptic setting}
	\label{subsec:elliptic-setting}
	
	Let $u\in W^2_p(\Omega)\cap C(\overline{\Omega})$, where $p\geq 2$ and $p>d/2$, satisfy
	\begin{equation}
		\label{eq:linear-lower-order}
		\mathcal{E}u
		:=
		\sum_{i=1}^{d}a_i\partial_{x_i x_i}u-cu
		\geq -f
		\quad\text{in }\Omega,
		\qquad
		u\leq 0
		\quad\text{on }\partial\Omega,
	\end{equation}
	where $f\in L_p(\Omega)$, $c\in L_{\infty}(\Omega)$ with $c\geq 0$, the measurable coefficient matrix
	$\boldsymbol{A}:=\operatorname{diag}(a_1,\ldots,a_d)$ is uniformly elliptic, satisfying
	\begin{equation}
		\label{ineq:ellipticity-condition-A}
		\sigma_1
		\leq a_i(\boldsymbol{x})
		\leq \sigma_2
		\quad\text{for a.e. }\boldsymbol{x}\in\Omega,
		\qquad i=1,\ldots,d.
	\end{equation}
	We further assume that $\boldsymbol{A}$ satisfies the Cordes condition~\eqref{ineq:Cordes-matrix}
	for a.e.\ $\boldsymbol{x}\in\Omega$ with some
	$\lambda\in(0,1]$.
	Following the notation of \cite{kuo2007new}, we define
	\begin{equation}
		\label{eq:def-rho-2-ast}
		\rho:=
		\rho_2^{\ast}(\boldsymbol{A})
		:=
		\frac{1}{\sqrt{d}}
		\left(
		\left(\sum_{i=1}^{d} a_i\right)^2
		-
		(d-1)\sum_{i=1}^{d} a_i^2
		\right)^{1/2}.
	\end{equation}
	The ellipticity~ \eqref{ineq:ellipticity-condition-A} and Cordes conditions~\eqref{ineq:Cordes-matrix} imply
	$
		\rho \geq \sqrt{\lambda} \, \sigma_1.
	$
	The following estimates are based on the results of \cite{kuo2007new} with $k=2$ in their notation.
	\begin{lemma}[ABP estimate {\cite[Corollary~4.2]{kuo2007new}}]
		\label{corollary:ABP-estimate-paper}
		Let $u\in W^2_p(\Omega)\cap C(\overline{\Omega})$ satisfy
		\eqref{eq:linear-lower-order}. Then
		\begin{equation}
			\label{ineq:ABP-estimate-paper}
			\sup_{\Omega}u
			\leq
			C_{\ref{ineq:ABP-estimate-paper}}|\Omega|^{2/d-1/p}
			\left\|
			\rho^{-1}f
			\right\|_{L_p(\Omega)},
		\end{equation}
		where
		$C_{\ref{ineq:ABP-estimate-paper}} (d,p,\sigma_1,\sigma_2,\lambda)>0$.
	\end{lemma}
	\begin{remark}
		\label{remark:ABP-estimate-paper}
		If $\mathcal{E}u=-f$ in $\Omega$ and $u=0$ on $\partial\Omega$, applying Lemma~\ref{corollary:ABP-estimate-paper} to both $u$ and $-u$ yields an $L_\infty(\Omega)$ estimate.
	\end{remark}
	For $\boldsymbol{y}\in\Omega$ and $R>0$, let $B_R(\boldsymbol{y})$ denote the open ball of radius $R$ centered at $\boldsymbol{y}$.
	For a function $u$ defined on a nonempty set $\mathcal{D}$, its oscillation over $\mathcal{D}$ is defined by
	$\operatorname*{osc}_{\mathcal{D}}u
	:=
	\sup_{\mathcal{D}}u-\inf_{\mathcal{D}}u
	$.
		\begin{lemma}[interior Hölder continuity
		{\cite[Theorem~4.3]{kuo2007new}}]
		\label{lem:interior-Holder-continuity}
		For any fixed $\boldsymbol{y}\in\Omega$ and $R>0$, set $B_r:=B_r(\boldsymbol{y})$ for $0<r\leq R$, with $B_R\subset\Omega$.
		Suppose that $u\in W^2_p(B_R)$ satisfies $\mathcal{E}u=f$ in $B_R$.
		Then, for any $0<\sigma<1$,
		\begin{equation}
			\label{ineq:oscillation-bound}
			\operatorname*{osc}_{B_{\sigma R}}u
			\leq
			C_{\ref{ineq:oscillation-bound}}\sigma^\alpha
			\left(
			\operatorname*{osc}_{B_R}u
			+
			R^{2-d/p}
			\left\|
			\rho^{-1}f
			\right\|_{L_p(B_R)}
			\right),
		\end{equation}
		where $\alpha\in(0,1)$ and $C_{\ref{ineq:oscillation-bound}}>0$ depend only on
		$d,p,\sigma_1,\sigma_2,\lambda$ and $R^2\|c\|_{L_\infty(\Omega)}$. 
		Consequently, for all $\boldsymbol{x}\in B_R$,
		\begin{equation}
			\label{ineq:interior-Holder-continuity}
			|u(\boldsymbol{x})-u(\boldsymbol{y})|
			\leq
			C_{\ref{ineq:oscillation-bound}}R^{-\alpha}|\boldsymbol{x}-\boldsymbol{y}|^{\alpha}
			\left(
			\operatorname*{osc}_{B_R}u
			+
			R^{2-d/p}
			\left\|
			\rho^{-1}f
			\right\|_{L_p(B_R)}
			\right).
		\end{equation}
	\end{lemma}
	
	\begin{remark}
		\label{rem:interior-Hölder-continuity} Lemma~\ref{lem:interior-Holder-continuity} yields only local Hölder continuity, i.e.,
		$
			u\in C^{0,\alpha}_{\mathrm{loc}}(\Omega),
		$
		since the estimates hold on balls compactly contained in $\Omega$.
	\end{remark}
	
	The interior Hölder estimate, together with a suitable boundary barrier, yields the following global regularity
	result.
	
	\begin{lemma}[global Hölder continuity]
		\label{lemm-Holder-continuity}
		Let $u\in W^2_p(\Omega)\cap C(\overline{\Omega})$ satisfy
		\[
		\mathcal{E}u=f
		\quad\text{in }\Omega,
		\qquad
		u=0
		\quad\text{on }\partial\Omega.
		\]
		Then there exist $\gamma\in(0,1)$ and $C_{\ref{ineq:Holder-bound-global}}>0$, depending only on $\Omega,d,p,\sigma_1,\sigma_2,\lambda$ and $\|c\|_{L_\infty(\Omega)}$, such that
		\begin{equation}
			\label{ineq:Holder-bound-global}
			\|u\|_{C^{0,\gamma}(\overline{\Omega})}
			\leq
			C_{\ref{ineq:Holder-bound-global}}\left(
			\|u\|_{L_\infty(\Omega)}
			+
			\left\|
			\rho^{-1}f
			\right\|_{L_p(\Omega)}
			\right).
		\end{equation}
	\end{lemma}

	\begin{proof}
		By Lemma~\ref{lem:interior-Holder-continuity}, $u$ is locally Hölder continuous in $\Omega$. It remains to control its behavior near the boundary. Fix $\boldsymbol{x}_0\in\partial\Omega$. By the uniform exterior sphere condition, there exists an exterior tangent ball $B_{R_0}(\boldsymbol{z})$ at $\boldsymbol{x}_0$. For sufficiently large $\mu>0$, the function
		\begin{equation*}
			\psi(\boldsymbol{x})
			:=
			R_0^{-\mu}
			-
			|\boldsymbol{x}-\boldsymbol{z}|^{-\mu}
		\end{equation*}
		is nonnegative in $\Omega$, vanishes at $\boldsymbol{x}_0$, and satisfies
		\begin{equation*}
			\mathcal{E}\psi\leq-C_0<0
			\quad\text{in }
			\Omega\cap B_{R_1}(\boldsymbol{x}_0),
		\end{equation*}
		for suitable constants $C_0,R_1>0$, independent of $\boldsymbol{x}_0$. For sufficiently small $\tau>0$, the barrier
		\[
		\Psi(\boldsymbol{x})
		:=
		\psi(\boldsymbol{x})
		+\tau|\boldsymbol{x}-\boldsymbol{x}_0|^2
		\]
		satisfies $\mathcal{E}\Psi\leq-C_0/2<0$ locally. Applying the ABP estimate of Lemma~\ref{corollary:ABP-estimate-paper} to suitable comparison functions involving $u$, $-u$, and $\Psi$ yields upper bounds for both $u$ and $-u$, and consequently a boundary Hölder estimate.
		In particular, there exist $\beta\in(0,1)$ and $C_1>0$, independent of $\boldsymbol{x}_0$, such that
		\[
		|u(\boldsymbol{x})-u(\boldsymbol{x}_0)|
		\leq
		C_1|\boldsymbol{x}-\boldsymbol{x}_0|^\beta
		\left(
		\|u\|_{L_\infty(\Omega)}
		+
		\left\|
		\rho^{-1}f
		\right\|_{L_p(\Omega)}
		\right)
		\]
		for $\boldsymbol{x}\in\Omega$ with $|\boldsymbol{x}-\boldsymbol{x}_0|<R_1$. 
		Combining this boundary estimate with Lemma~\ref{lem:interior-Holder-continuity}
		gives the claimed global Hölder estimate, with a possibly smaller exponent $\gamma\in(0,1)$.
	\end{proof}
	
	\subsection{Parabolic setting}
	\label{subsec:parabolic-setting}
	
	Let $Q_T:=\Omega\times(0,T]$, where $\Omega$ is as above. 
   Let $u\in W^{2,1}_{\bar p}(Q_T)\cap C(\overline{Q_T})$, where $\bar p\in\mathbb{N}$ satisfies
   $\bar p>(d+2)/2$,
	\begin{equation}
		\label{eq:linear-lower-order-parabolic}
		\mathcal{P}u
		:=
		\partial_t u
		-
		\sum_{i=1}^{d}a_i\partial_{x_i x_i}u
		+cu
		\leq f
		\quad\text{in }Q_T,
	\end{equation}
	with
	\begin{equation}
		\label{ineq:boundary-parabolic}
		u\leq0
		\quad\text{on }\partial_p Q_T
		:= \left( \partial\Omega\times[0,T]\right)  \cup \left( \Omega\times\{0\}\right), 
	\end{equation}
	where $f\in L_{\bar p}(Q_T)$ and
	$c\in L_\infty(Q_T)$ with $c\geq0$.
	The measurable space-time dependent diffusion matrix $\boldsymbol{A}:=\operatorname{diag}(a_1,\ldots,a_d)$ satisfies the ellipticity and Cordes conditions \eqref{ineq:ellipticity-condition-A} and \eqref{ineq:Cordes-matrix}, respectively, for almost every $(\boldsymbol{x},t)\in Q_T$. We also use the notation $\rho=\rho_2^\ast(\boldsymbol{A})$ from \eqref{eq:def-rho-2-ast}, now interpreted as a space-time dependent quantity.
	
	\begin{lemma}[ABP estimate
		{\cite[Theorem~1]{kuo2008maximum}}]
		\label{corollary:ABP-estimate-paper-parabolic}
		Let $u\in W^{2,1}_{\bar p}(Q_T)
		\cap C(\overline{Q_T})$ satisfy
		\eqref{eq:linear-lower-order-parabolic}
		and \eqref{ineq:boundary-parabolic}. Then
		\begin{equation*}
			\sup_{Q_T}u
			\leq
			C(Q_T,\bar p,\sigma_1,\sigma_2, \lambda)
			\left\|
			\rho^{1/\bar p-1}f
			\right\|_{L_{\bar p}(Q_T)}
			.
		\end{equation*}
	\end{lemma}
	For $\bar p\leq d+1$, the refined estimate
	\cite[(26)]{kuo2008maximum} gives
	$C_{\ref{ineq:ABP-estimate-refined-parabolic}}(d,\bar p)>0$ with
	\begin{equation}
		\label{ineq:ABP-estimate-refined-parabolic}
		\sup_{Q_T}u
		\leq
		C_{\ref{ineq:ABP-estimate-refined-parabolic}}
		(\operatorname{diam}\Omega)^{2-(d+2)/\bar p}
		\left\|
		\rho^{1/\bar p-1}f
		\right\|_{L_{\bar p}(Q_T)}.
	\end{equation}
	
	The a priori estimate~\eqref{ineq:ABP-estimate-refined-parabolic},
	combined with the Krylov--Safonov argument
	\cite{N_V_Krylov_1981}, yields the following
	interior Hölder estimate; see also \cite{kuo2008maximum}.
	For a space-time cylinder $Q$, we use the parabolic Hölder seminorm
	\[
	[u]_{C^{0,\alpha}(Q)}
	:=
	\sup_{\substack{
			(\boldsymbol{x},t),(\boldsymbol{y},s)\in Q\\
			(\boldsymbol{x},t)\neq(\boldsymbol{y},s)}}
	\frac{
		|u(\boldsymbol{x},t)-u(\boldsymbol{y},s)|
	}{
		\left(
		|\boldsymbol{x}-\boldsymbol{y}|
		+|t-s|^{1/2}
		\right)^\alpha
	}.
	\]
	
	\begin{lemma}[interior Hölder continuity]
		\label{lemm:interior-Holder-parabolic}
		For a fixed $(\boldsymbol{y},s)\in Q_T$, let
		\[
		Q_r:=B_r(\boldsymbol{y})\times(s-r^2,s],
		\qquad 0<r\leq R,
		\]
		with $Q_R\subset Q_T$.
		Suppose that $u\in W^{2,1}_{\bar p}(Q_R)\cap C(\overline{Q}_R)$, where $\bar p\in\mathbb{N}$ and $(d+2)/2<\bar p\leq d+1$, satisfies $\mathcal Pu=f$ in $Q_R$.
		Then there exist $\alpha\in(0,1)$ and $C_{\ref{ineq:parabolic-interior-Holder}}>0$, depending only on $d,\bar p,\sigma_1,\sigma_2,\lambda$ and $R^2\|c\|_{L_\infty(Q_R)}$, such that, for every $0<\sigma<1$,
		\[
		\operatorname*{osc}_{Q_{\sigma R}}u
		\leq
		C_{\ref{ineq:parabolic-interior-Holder}}\sigma^\alpha
		\left(
		\operatorname*{osc}_{Q_R}u
		+
		R^{2-(d+2)/\bar p}
		\left\|
		\rho^{1/\bar p-1}f
		\right\|_{L_{\bar p}(Q_R)}
		\right).
		\]
		Consequently, for all $(\boldsymbol{x},t)\in Q_R$,
		\begin{equation}
			\label{ineq:parabolic-interior-Holder}
			|u(\boldsymbol{x},t)-u(\boldsymbol{y},s)|
			\leq
			C_{\ref{ineq:parabolic-interior-Holder}}R^{-\alpha}
			\bigl(|\boldsymbol{x}-\boldsymbol{y}|+|t-s|^{1/2}\bigr)^{\alpha}
			M_R,
		\end{equation}
		where $M_R:=\operatorname*{osc}_{Q_R}u
		+
		R^{2-(d+2)/\bar p}
		\left\|
		\rho^{1/\bar p-1}f
		\right\|_{L_{\bar p}(Q_R)}$.
	\end{lemma}
	\begin{proof}[Sketch of proof]
	Following the proof of \cite[Lemma~4.3]{N_V_Krylov_1981},
	we first assume smooth coefficients and decompose the
	solution into a homogeneous part and an inhomogeneous
	part with zero parabolic boundary values.
	The homogeneous part is controlled by the interior
	Krylov--Safonov Hölder estimate
	\cite[Lemma~4.1]{N_V_Krylov_1981}, while the
	inhomogeneous part is bounded using the refined
	parabolic ABP estimate
	\eqref{ineq:ABP-estimate-refined-parabolic}.
	Combining these estimates and applying a suitable
	scaling argument yields the oscillation-decay estimate,
	from which the pointwise Hölder estimate follows.
	The estimates are then extended to measurable
	coefficients by approximation.
	The zeroth-order term is incorporated into the
	right-hand side.
	Finally, the use of backward parabolic cylinders
	and the continuity of the solution allow the
	estimates to extend to the final time.
	The interior Hölder estimate, together with suitable
	barriers near the parabolic boundary, yields the following
	global regularity result.
	\end{proof}

	\begin{lemma}[global parabolic Hölder continuity]
		\label{lemm:global-Holder-parabolic}
		Let
		$u\in W^{2,1}_{\bar p}(Q_T)\cap C(\overline{Q_T})$
		satisfy
		\[
		\mathcal Pu=f
		\quad\text{in }Q_T,
		\qquad
		u=0
		\quad\text{on }\partial_p Q_T.
		\]
		Then there exist $\gamma\in(0,1)$ and $C_{\ref{ineq:Holder-bound-global-parabolic}}>0$,
		depending only on
		$\Omega,T,d,\bar p,\sigma_1,\sigma_2,\lambda$
		and $\|c\|_{L_\infty(Q_T)}$, such that
		\begin{equation}
			\label{ineq:Holder-bound-global-parabolic}
			\|u\|_{C^{0,\gamma}(\overline{Q_T})}
			\leq
			C_{\ref{ineq:Holder-bound-global-parabolic}}\left(
			\|u\|_{L_\infty(Q_T)}
			+
			\left\|
			\rho^{1/\bar p-1}f
			\right\|_{L_{\bar p}(Q_T)}
			\right).
		\end{equation}
	\end{lemma}
	
	\begin{proof}
		We first consider
		$(d+2)/2<\bar p\leq d+1$. By Lemma~\ref{lemm:interior-Holder-parabolic}, $u$ is locally Hölder continuous in $Q_T$. It remains to establish uniform Hölder estimates near the parabolic boundary. For $\boldsymbol{x}_0\in\partial\Omega$, let $B_{R_0}(\boldsymbol{z})$ be an exterior tangent ball and define
		\[
		\psi(\boldsymbol{x})
		:=
		R_0^{-\mu}
		-
		|\boldsymbol{x}-\boldsymbol{z}|^{-\mu}.
		\]
		For sufficiently large $\mu>0$, there exist $R_1,C_0>0$, independent of $\boldsymbol{x}_0$, such that
		\begin{equation*}
			\mathcal P\psi\geq C_0
			\quad\text{in }
			(\Omega\cap B_{R_1}(\boldsymbol{x}_0))
			\times(0,T].
		\end{equation*}
		For reference points $(\boldsymbol{x}_0,t_0)
		\in\partial\Omega\times[0,T]$ and
		$(\boldsymbol{x}_0,0)\in\Omega\times\{0\}$,
		respectively, we use the following local barriers,
		with sufficiently small $\tau>0$:
		\[
		\begin{aligned}
			\Psi_1(\boldsymbol{x},t)
			&=
			\psi(\boldsymbol{x})
			+\tau|\boldsymbol{x}-\boldsymbol{x}_0|^2
			+\tau|t-t_0|,
			&&\text{near }\partial \Omega \times [0,T],\\
			\Psi_2(\boldsymbol{x},t)
			&=
			\tau|\boldsymbol{x}-\boldsymbol{x}_0|^2 + t,
			&&\text{near }\Omega \times \{0\}.
		\end{aligned}
		\]
		Each barrier is nonnegative in the corresponding local cylinder, vanishes at the reference boundary point, and satisfies $\mathcal P\Psi_i\geq C_i>0$ almost everywhere in that cylinder.
		Applying the refined parabolic ABP estimate \eqref{ineq:ABP-estimate-refined-parabolic} to suitable comparison functions constructed from $u$, $-u$, and these barriers yields uniform boundary Hölder estimates. Consequently, there exist $\beta\in(0,1)$ and $C>0$, independent of the boundary point, such that
		\begin{equation*}
			|u(\boldsymbol{x},t)
			-u(\boldsymbol{x}_0,t_0)|
			\leq
			C\delta^\beta
			\left(
			\|u\|_{L_\infty(Q_T)}
			+
			\left\|
			\rho^{1/\bar p-1}f
			\right\|_{L_{\bar p}(Q_T)}
			\right),
		\end{equation*}
		where
		\[
		\delta
		:=
		|\boldsymbol{x}-\boldsymbol{x}_0|
		+|t-t_0|^{1/2},
		\]
		for $(\boldsymbol{x}_0,t_0)\in\partial_p Q_T$
		and $(\boldsymbol{x},t)\in Q_T$ sufficiently close
		to $(\boldsymbol{x}_0,t_0)$.
		Combining this boundary estimate with the interior estimate of Lemma~\ref{lemm:interior-Holder-parabolic} gives \eqref{ineq:Holder-bound-global-parabolic} for some $\gamma\in(0,1)$.
		For $\bar p>d+1$, the result follows by applying the preceding argument with exponent $d+1$ and using Hölder's inequality and the uniform bounds on $\rho$.
	\end{proof}
		
   \section{Example of regularized coefficients}
    \label{exam:regularized-coefficients}
   
		For any $v\in W_q$, let $\tilde v:= E[v]$, where
		\[
		E:W^2_q(\Omega)\to W^2_q(\mathbb{R}^d)
		\]
		is a bounded linear extension operator satisfying
		\begin{equation}
			\label{ineq:continuity-extension}
			\|\tilde{v}\|_{W^{2}_q(\mathbb{R}^d)} \le C_{\ref{ineq:continuity-extension}} \|v\|_{W^{2}_q(\Omega)}.
		\end{equation}
		For $i= 1, \cdots, d$ and any $v \in W_q$, we define,
		for any $\boldsymbol{x} \in \Omega$, the scaled mollification operator
		\begin{equation}
			\label{oper:convolution-scaled}
			\mathcal{S}_{i,\varepsilon}[v](\boldsymbol{x}) :=
			K_v \; \bigl(\eta_{\varepsilon}
			\ast \partial_{x_i x_i}\tilde{v}\bigr)(\boldsymbol{x})
			\quad\text{with  }
			K_v:=\left( \left\| v \right\|_{W^{2}_q(\Omega)} + C_{\ref{oper:convolution-scaled}} \right)^{-1}
		\end{equation}
		where $C_{\ref{oper:convolution-scaled}}>0$ is an arbitrary but fixed constant and $\eta_{\varepsilon}$ denotes the standard mollifier.
		The scaling factor $K_v$
		is used to ensure that	$\mathcal{S}_{i, \varepsilon}[v]$ admits a modulus of continuity that is uniform with respect to $v$.
		Next, we define a smooth approximation of the coefficient selection by
		\begin{equation*}
			a_{\varepsilon}(s) := \frac{\sigma_2 - \sigma_1}{2} \Bigl( 1 + \tanh \frac{s}{\varepsilon} \Bigr) 
			+
			\sigma_1.
		\end{equation*}
			Finally, the regularized coefficient is defined by
		\begin{equation}
			\label{oper:regularized-coefficient-convolution}
			a_{i,\varepsilon}[v](\boldsymbol{x}) := a_{\varepsilon}\bigl(\mathcal{S}_{i,\varepsilon}[v](\boldsymbol{x})\bigr)
			\quad \text{for all } \boldsymbol{x} \in \Omega.
		\end{equation}
		Hence, by continuity of the extension, convolution, scaling, and composition with \(a_\varepsilon\), the map
		$
		a_{i,\varepsilon}: W_q \rightarrow C(\overline{\Omega})
		$
		is continuous.
		\paragraph{ Compactness of $a_{i,\varepsilon}$}  
		We first show that the operator $\mathcal{S}_{i,\varepsilon} : W_q \to C(\overline{\Omega})$ is compact. Indeed, using Young's convolution inequality 
		$
			\left\| f \ast g \right\|_{L_r(\mathbb{R}^d)}
			\leq 
			\left\| f \right\|_{L_s(\mathbb{R}^d)}
			\left\| g \right\|_{L_q(\mathbb{R}^d)},
		$
        for $1\leq s,q,r\leq\infty$ with
        $		s^{-1}+q^{-1}=r^{-1}+1$,
		we have
		\begin{multline}
			\label{ineq:uniform-boundedness-convolution-scaled}
			\| \mathcal{S}_{i,\varepsilon}[v] \|_{L_\infty(\Omega)}
			\le 
			K_v
			\| \eta_{\varepsilon} \ast \partial_{x_i x_i} \tilde{v} \|_{L_\infty(\mathbb{R}^d)}
			\\
			\le 
			K_v
			\| \eta_{\varepsilon} \|_{L_{\frac{q}{q-1}}(\mathbb{R}^d)} \, \| \tilde{v} \|_{W^{2}_q(\mathbb{R}^d)}
			\le C_{\varepsilon} 
			K_v \| v\|_{W^{2}_q(\Omega)}
			\le
			C_{\varepsilon} ,
		\end{multline}
		where $C_{\varepsilon}$ scales like ${\varepsilon}^{-d/q}$.  
		Moreover, for any multi-index $\boldsymbol{k}\in\mathbb{N}_0^d$,
		$
		\partial^{\boldsymbol{k}} \bigl(\eta_{\varepsilon} \ast \partial_{x_i x_i} \tilde{v} \bigr)
		= (\partial^{\boldsymbol{k}} \eta_{\varepsilon}) \ast \partial_{x_i x_i} \tilde{v},
		$
		so that
		\begin{equation}
			\label{ineq:upper-bound-derivative-S-scaled}
			\begin{aligned}
			K_v
			\|\partial^{\boldsymbol{k}} (\eta_{\varepsilon} \ast \partial_{x_i x_i} \tilde{v})\|_{L_\infty(\mathbb{R}^d)} 
			& \le
			K_v \|\partial^{\boldsymbol{k}} \eta_{\varepsilon}\|_{L_{\frac{q}{q-1}}(\mathbb{R}^d)} \, \|\tilde{v}\|_{W^{2}_q(\mathbb{R}^d)}
			\\
			&  \le
			K_v\frac{ C_{\varepsilon}}{{\varepsilon}^{|\boldsymbol{k}|}}
			\|v\|_{W^{2}_q(\Omega)}
			\le
			\frac{ C_{\varepsilon}}{{\varepsilon}^{|\boldsymbol{k}|}}
			.
		\end{aligned}
		\end{equation}
		For any sequence $\{v_m\}_m\subset W_q$,
		by \eqref{ineq:uniform-boundedness-convolution-scaled}
		and \eqref{ineq:upper-bound-derivative-S-scaled}, the sequence
		$
		\left\{\mathcal{S}_{i,\varepsilon}[v_m]\right\}_m
		\subset C(\overline{\Omega})
		$
		is uniformly bounded and equicontinuous on $\overline{\Omega}$. By the Arzelà--Ascoli theorem,
		$\mathcal{S}_{i,\varepsilon}[v_m]$ has a uniformly convergent subsequence in $C(\overline{\Omega})$.
		Therefore, for each fixed $\varepsilon>0$, the operator $\mathcal{S}_{i,\varepsilon}: W_q \to C(\overline{\Omega})$ is compact. 
		Since $a_{\varepsilon}$ is smooth, the composition $a_{i,\varepsilon} = a_{\varepsilon} \circ \mathcal{S}_{i,\varepsilon}$ is compact.
		\paragraph{Pointwise convergence}  
		For any $v \in W_q$,
		\begin{equation*}
			\lim_{\varepsilon \to 0} \mathcal{S}_{i,\varepsilon}[v](\boldsymbol{x}) 
			= 
			K_v
			\lim_{\varepsilon \to 0} (\eta_\varepsilon \ast \partial_{x_i x_i} \tilde{v})(\boldsymbol{x}) 
			= 
			K_v \partial_{x_i x_i} v(\boldsymbol{x})
			\quad \text{for a.e.\ } \boldsymbol{x}\in\Omega.
	\end{equation*}
		Hence,
		\begin{equation*}
			\lim_{\varepsilon \to 0}
			\text{dist}\left( 
			a_{i,\varepsilon}[v](\boldsymbol{x})
			,
			\operatorname*{arg\,max}_{\alpha \in [\sigma_1,\sigma_2]}
			\left\lbrace   \alpha\, \partial_{x_i x_i} v (\boldsymbol{x}) \right\rbrace  
			\right) =0,
			\quad \text{for a.e.\ } \boldsymbol{x}\in\Omega.
		\end{equation*}
		\paragraph{Uniform modulus of continuity}
		For the following estimate, we consider
		$\mathcal{S}_{i,\varepsilon}[v]$ and $a_{i,\varepsilon}[v]$
		as functions defined on $\mathbb{R}^d$ by the same formulas as above.
		Since $a_{\varepsilon}(s)$ is smooth with derivative
		$
		{a}^{\prime}_{\varepsilon}(s)
		=
		(2 \varepsilon)^{-1}(\sigma_2- \sigma_1) ~\mathrm{sech}^2(s/\varepsilon),
		$
		we have 
		$
		\left| 
		{a}^{\prime}_{\varepsilon}(s)
		\right| 
		\le
		(\sigma_2- \sigma_1)/(2 \varepsilon)
		~~
		\text{ for all } s \in \mathbb{R}.
		$
		On the other hand, the upper bound \eqref{ineq:upper-bound-derivative-S-scaled} implies that for any $v \in W_q$,
		$
		\left\|  \nabla \mathcal{S}_{i, \varepsilon}[v] \right\|_{L_{\infty}(\mathbb{R}^d)}\le 
		{C_{\varepsilon}}/{\varepsilon}.
		$
		Therefore,
		for any $\boldsymbol{x} \in \mathbb{R}^d$,
		\begin{equation*}
		\left| \nabla a_{i, \varepsilon}[v](\boldsymbol{x}) \right| 
		= 
		\left| 
		a^{\prime}_{\varepsilon}\left(  
		\mathcal{S}_{i, \varepsilon}[v](\boldsymbol{x})
		\right) 
		\nabla \mathcal{S}_{i, \varepsilon}[v](\boldsymbol{x})
		\right| 
		\le
		 C_{\varepsilon} \left( \sigma_2 - \sigma_1\right) /(2 \varepsilon^2)
		.
		\end{equation*}
		This bound is independent of $v$. Now, for any $\boldsymbol{x}, \boldsymbol{y} \in \mathbb{R}^d$, 
		\begin{equation*}
		\left| 
		a_{i, \varepsilon}[v](\boldsymbol{x})
		-
		a_{i, \varepsilon}[v](\boldsymbol{y})
		\right| 
		\le
		\left\| 
		\nabla a_{i, \varepsilon}[v]
		\right\|_{L_{\infty}(\mathbb{R}^d)}\left| \boldsymbol{x} - \boldsymbol{y} \right| 
		\le
		\frac{C_{\varepsilon}\left( \sigma_2 - \sigma_1\right) }{2 \varepsilon^2} 
		\left| \boldsymbol{x} - \boldsymbol{y} \right| .
		\end{equation*}
		Thus,
		\[
		\omega[a_{i,\varepsilon}[v]](r)
		\le
		\frac{C_{\varepsilon}(\sigma_2-\sigma_1)}{2\varepsilon^2}r,
		\qquad r\ge0,
		\]
		and hence, for each fixed $\varepsilon>0$, the modulus
		of continuity is bounded uniformly with respect to $v$.
		\paragraph{Preservation of the lower and upper bounds}
		Since 
		$
		\sigma_1
		\leq
		a_{\varepsilon}
		\leq
		\sigma_2
		$,		
		it follows that for any $v \in W_q$
		\begin{equation*}
		\sigma_1 
		\leq
		a_{i, \varepsilon}\left[ v \right] (\boldsymbol{x})
		\leq
		 \sigma_2
		\quad \text{for all }
		\boldsymbol{x} \in \Omega.
		\end{equation*}	
	
	\bibliographystyle{siamplain}
	\bibliography{references}
	
\end{document}